\documentclass[11pt]{amsart}
\pdfoutput=1
\usepackage[T1]{fontenc}
\usepackage{lmodern}
\usepackage[utf8]{inputenc}
\usepackage[margin=1in]{geometry}
\usepackage{amssymb,amsmath,amsthm,enumitem,booktabs}
\usepackage{tikz}
\usepackage{longtable}
\usepackage[colorlinks=true,linkcolor=blue,citecolor=blue]{hyperref}
\hypersetup{pdftitle={Finiteness of logarithmic Hitchin systems of fixed dimension},pdfauthor={Victor Alekseev}}
\numberwithin{equation}{section}

\newtheorem{theorem}{Theorem}[section]
\newtheorem{proposition}[theorem]{Proposition}

\newtheorem{corollary}[theorem]{Corollary}
\newtheorem*{corollary*}{Corollary}
\theoremstyle{definition}
\newtheorem{remark}[theorem]{Remark}
\newtheorem{example}[theorem]{Example}
\newtheorem{setting}[theorem]{Setting}
\theoremstyle{plain}
\newtheorem{thmalph}{Theorem}

\newcommand{\C}{\mathbb{C}}
\newcommand{\Z}{\mathbb{Z}}
\newcommand{\PP}{\mathbb{P}}
\renewcommand{\O}{\mathcal{O}}
\newcommand{\cA}{\mathcal{A}}
\newcommand{\cL}{\mathcal{L}}
\newcommand{\g}{\mathfrak{g}}
\newcommand{\hh}{\mathfrak{h}}
\newcommand{\leven}{l_{\mathrm{even}}}
\DeclareMathOperator{\Aut}{Aut}
\DeclareMathOperator{\Spec}{Spec}
\DeclareMathOperator{\im}{Im}
\DeclareMathOperator{\rk}{rk}
\DeclareMathOperator{\Hom}{Hom}
\DeclareMathOperator{\End}{End}
\DeclareMathOperator{\tr}{tr}
\DeclareMathOperator{\ord}{ord}

\title{Finiteness of logarithmic Hitchin systems of fixed dimension}

\author{Victor Alekseev}
\address{Department of Mathematics, University of Pennsylvania, Philadelphia, PA 19104, USA}
\email{alexeev@sas.upenn.edu}
\subjclass[2020]{Primary 14H60; Secondary 14H70, 53D30, 17B08}

\begin{document}

\begin{abstract}
A Hitchin system is a symplectic leaf of the moduli space of logarithmic $G$-Higgs pairs on a pointed curve, together with its Hitchin map. We ask how many leaves of dimension $2r$ occur, up to isomorphism, over all classical groups $G$ and all nilpotent residues. We prove that on a fixed pointed curve there are finitely many such varieties, except for $SL(n)$ in genus $g \ge 1$, where each leaf is an abelian cover of one of finitely many varieties. The proof rests on a necessary condition for the existence of a stable pair on $\PP^1$, which extends a condition of Crawley-Boevey to all classical groups and all bundles of degree $0$. The bounds are explicit: a stable pair with $G\subset GL(n)$ whose leaf has dimension $2r>0$ has $n \le 40r+721$, $g\le r+1$, and at most $2n+4r$ poles. Every other leaf is assembled from stable pairs for smaller groups. Leaves of dimension zero are the exception: they occur for infinitely many groups. Their residue data lie in $37$ sporadic cases and seven infinite families, and every datum of one family is realized.
\end{abstract}

\maketitle

\section{Introduction} 
Let $C$ be a smooth projective curve of genus $g$ and $D\subset C$ an effective reduced divisor. The moduli space $\mathcal M_G(C,D)$ of semistable $G$-Higgs pairs on $C$ with simple poles at $D$ is a Poisson variety. Its symplectic leaves have constant conjugacy classes of the residues of the Higgs field. A pair is \emph{regularly stable} if it is stable and its automorphism group is the center of $G$. Call a leaf through such a pair a \emph{regular leaf}. For nilpotent residues the conjugacy classes are recorded by a tuple of partitions $\lambda^\bullet$ called the \emph{residue datum}. Its \emph{rank} $r$ is given by $2r=(2g-2)\dim G+\sum_p\dim\lambda^p+2\dim Z(G)$, where $\dim\lambda^p$ is the dimension of the orbit, so that a regular leaf has dimension $2r$. The Hitchin map makes each leaf an integrable system, the Hitchin system.

We ask how many symplectic leaves of dimension $2r$ can appear in the spaces $\mathcal M_G(C,D)$,  over all classical groups $G$, that is, $GL(n)$, $SL(n)$, $Sp(n)$, $O(n)$, and $SO(n)$ for $n\ge3$, where for $GL(n)$ we take pairs of degree $0$.

\begin{thmalph}[\S\ref{sec:proofA}]\label{thm:stable}
Let $G$ be a classical group and $r\ge1$. Stable $G$-pairs with nilpotent residues and residue datum of rank $r$ occur for finitely many groups, genera and residue data. For such a pair $n\le40r+721$, the genus is at most $r+1$, and the Higgs field has at most $2n+4r$ poles.
\end{thmalph}

Thus, the size of the group grows at most linearly with the leaf dimension. If $g>0$, the count is elementary and yields $n\le 4r$. The difficulty is concentrated on $\PP^1$, where the bound uses stability through the effectiveness of the residue datum (Theorem~\ref{thm:main}). For $r=0$ finiteness fails, and we classify the possible residue data instead (Theorem~\ref{thm:rankzero}).

A leaf that is not regular is assembled from stable pairs for smaller groups (Proposition~\ref{prop:leafstructure}, \S\ref{sec:factors}), so the theorem controls all leaves:

\begin{corollary*}[\S\ref{sec:proofcor}]
Let $(C,D)$ be fixed. Among the leaves with nilpotent residues of the spaces $\mathcal M_G(C,D)$, over all classical groups $G$,
\begin{enumerate}[label=(\alph*),nosep]
\item there are finitely many regular leaves of each positive dimension;
\item there are finitely many symplectic leaves of each dimension up to isomorphism as algebraic varieties, except for $SL(n)$ in genus $g\ge1$, where they are abelian covers of finitely many varieties.
\end{enumerate}
\end{corollary*}

Three phenomena shape the corollary. A leaf repeats in larger groups: on $\PP^1$, for a regularly stable $SL(k)$-pair $(F,\phi)$, the leaf of $(F,\phi)\oplus(\O^{\oplus m},0)$ in $\mathcal M_{SL(k+m)}$ is not regular, but it is isomorphic to the regular leaf of $(F,\phi)$ in $\mathcal M_{SL(k)}$ (\S\ref{sec:factors}), so (b) counts leaves up to isomorphism. Regular leaves of dimension $0$ occur for infinitely many groups, for instance for $SO(n)$ for every $n\equiv3\pmod4$ (Proposition~\ref{ex:familyb}), so (a) needs positive dimension. In (b) the pairs of such leaves occur as factors of other leaves, and they affect a leaf only through finite data. For $SL(n)$ in genus $g\ge1$ the determinant condition gives infinitely many leaves of dimension $2g$ (Example~\ref{ex:SLexception}).

\subsection{Residue data and effectiveness}
Let $G$ be $SL(n)$ (type $A$), $Sp(n)$ (type $C$) or $SO(n)$ (types $B$ and $D$, $n \ge 3$). A nilpotent orbit is determined by the Jordan type of its elements, except in type $D$, where a partition with only even parts gives two orbits and stands for either of them. A partition $\lambda$ of $n$ is a \emph{$G$-partition} if it is the Jordan type of a nilpotent element of $\g$: odd parts have even multiplicity in type $C$, and even parts have even multiplicity in types $B$ and $D$.

We always sort the partition so that its parts are non-increasing. For a partition $\lambda$ we denote the transposed partition by $\lambda^\vee$ and the number of parts by $l = \lambda^\vee_1$. The notation for a partition is $[a_1^{m_1}, \dots, a_k^{m_k}]$, where $m_i$ is the multiplicity of a part of size $a_i$. A multiplicity given by a formula in $n$, as in $[3^{n/3}]$, is assumed to be a non-negative integer and the partition to be a $G$-partition, which restricts $n$. The zero orbit has partition $[1^n]$, and a Higgs field with zero residue at a point of $D$ is holomorphic there, so the point can be deleted. We thus exclude the partitions $[1^n]$ without loss of generality, and call the remaining points of $D$, the poles of the Higgs field, the \emph{punctures}.

A \emph{residue datum} of genus $g$ and rank $r$ is a $d$-tuple $\lambda^\bullet=(\lambda^p)_{p=1}^d$ of $G$-partitions with
\[
2r=(2g-2)\dim G+\sum_{p=1}^d\dim\lambda^p,
\]
where $\dim\lambda$ is the dimension of the nilpotent orbit of Jordan type $\lambda$ \cite[Cor.~6.1.4]{collingwood1993nilpotent}. This is the rank defined above, as the center of $G$ is finite. By Proposition~\ref{prop:nontop}, the leaf passing through a regularly stable pair on a curve of genus $g$ with non-zero residues of types $\lambda^\bullet$ has dimension $2r$. When the genus is not mentioned it is $0$, and then $d\ge3$ if $r\ge0$, since $\sum_p\dim\lambda^p\ge2\dim G$ and every orbit has dimension less than $\dim G$.

Put $d_n:=n(d-2)-\sum_pl_p$, where $l_p$ is the number of parts of $\lambda^p$, and call $d_n=0$ the \emph{wall condition}. A residue datum is \emph{affine rectangular} if every $\lambda^p$ is a rectangle $[M_p^{n/M_p}]$ and $\sum_p(1-1/M_p)=2$, that is, $(M_p)_{p=1}^d$ is one of $(2,2,2,2)$, $(3,3,3)$, $(2,4,4)$, $(2,3,6)$. Each tuple gives an infinite family of residue data.

A residue datum is \emph{effective} if
\begin{itemize}[nosep]
\item in type $A$: $d_n\ge0$, and $n=\max_pM_p$ if the datum is affine rectangular;
\item in type $C$: $d_n\ge0$;
\item in types $B$ and $D$: $d_n\ge0$, or $d_n=-2$ and every partition has a part $1$.
\end{itemize}

The finiteness comes from one observation: the residue datum of a stable pair on $\PP^1$ is effective (Propositions~\ref{prop:positivity} and~\ref{prop:affrect}). Indeed $\det\phi$ is a section of a line bundle of degree $d_n$ and if it vanishes identically, the kernel and the image of $\phi$ yield a destabilizing subbundle, with one exception in types $B$ and $D$. In the language of Crawley-Boevey \cite[\S5]{crawleyboevey2003matrices}, $d_n\ge0$ says that the dimension vector attached to $\lambda^\bullet$ lies in the fundamental region of a star-shaped quiver, and the condition on affine rectangular data excludes the multiples $m\delta$, $m\ge2$, of the minimal imaginary root of an affine quiver (Remark~\ref{rem:quiver}).

\begin{thmalph}[\S\ref{sec:proofB}]\label{thm:main}
     Let $\lambda^\bullet$ be an effective residue datum of rank $r\ge1$. Then one of the following holds:
\begin{enumerate}[label=(\alph*),nosep]
\item type $A$: $n\le12r-6$ and $d\le2n+2r-2$;
\item type $A$: $\lambda^\bullet$ is one of the four affine rectangular data with $n=\max_pM_p$, and $r=1$;
\item types $B$ and $C$: $d_n\ge0$, $n\le24r+9$ and $d\le2n+4r$;
\item type $D$: $d_n\ge0$, $n\le40r+720$ and $d\le n+r+2$;
\item types $B$ and $D$: $d_n=-2$, and removing a part $1$ from every partition gives a residue datum of rank $r$ for $SO(n-1)$ with $d_{n-1}=0$.
\end{enumerate}
In particular, there are finitely many effective residue data of each rank $r\ge1$.
\end{thmalph}

In rank $0$ the bound fails, and we classify the effective data instead.

\begin{thmalph}[\S\ref{sec:rankzero}]\label{thm:rankzero}
    Let $\lambda^\bullet$ be an effective residue datum of rank $0$. Then it is of type $B$, $C$ or $D$, and belongs to the following list:
\begin{enumerate}[label=(\alph*),nosep]
\item types $B$, $C$ and $D$: $[3^{n/3}]^3$;
\item type $B$: $[3,2^{(n-3)/2}]^2,[n]$;
\item type $B$: $[3,2^{(n-3)/2}],[4^{(n-3)/4},3]^2$ or $[2^{(n-1)/2},1],[5,4^{(n-5)/4}]^2$;
\item type $D$: $[2^{n/2}],[5,4^{n/4-2},3]^2$, $[4^{n/4}]^2,[3,2^{n/2-2},1]$ or $[2^{n/2}]^2,[3,2^{n/2-2},1]^2$;
\item type $B$: $[2^2,1]^5$; $[2^2,1]^3,[5]$; $[2^4,1]^3,[3^3]$; $[2^4,1],[3^3],[9]$; $[3,2^6],[3^5],[5^3]$; $[2^{10},1],[3^7],[7^3]$;
\item type $D$: one of the $31$ data of the table of Appendix~\ref{sec:rigidtable}, with $n\le36$;
\item types $B$ and $D$: $d_n=-2$, and removing a part $1$ from every partition gives a residue datum of rank $0$ for $SO(n-1)$ with $d_{n-1}=0$.
\end{enumerate}
In particular, effective residue data of rank $0$ exist for infinitely many $n$, in the families (a)--(d).
\end{thmalph}

Every datum of family (b) is the residue datum of a regular leaf of dimension $0$ (Proposition~\ref{ex:familyb}). For the other data of Theorem~\ref{thm:rankzero}, and for those of Theorem~\ref{thm:main}, we do not know which carry a regular leaf. This is essentially an additive Deligne--Simpson problem, which is open outside type $A$.

\subsection{Idea of the proof}

As stable pairs on $\PP^1$ have effective residue data, Theorem~\ref{thm:stable} follows from Theorem~\ref{thm:main}, together with an elementary count in positive genus (Section~\ref{sec:stableP1}).

Let us outline the proof of Theorem~\ref{thm:main} in type $A$. Let $\Delta^0_p=\sum_{i<j}(\lambda^p_i-\lambda^p_j)$ be the \emph{excess} of $\lambda^p$. It is non-negative and vanishes if and only if $\lambda^p$ is a rectangle. On $\PP^1$ the rank formula reads (Proposition~\ref{prop:rank_identity})
\[
2r-2=n\,d_n+\sum_p\Delta^0_p.
\]
For an effective datum $d_n \ge 0$, so $n\,d_n\le2r-2$, and for $n>2r-2$ the residue datum satisfies the wall condition $d_n=0$. In this case we can write the same identity as
\[
2r-2=-n\chi+\sum_{w_p=\infty}(\Delta^0_p-l_p),\qquad \chi=2-\sum_p\Bigl(1-\frac1{w_p}\Bigr),
\]
where $w_p=M$ for a rectangle $[M^{n/M}]$ and $w_p=\infty$ otherwise (Proposition~\ref{lem:euler}). Here $\chi$ is the Euler characteristic of a sphere orbifold with orbifold points $p\in D$ of order $w_p$ (cone points if $w_p < \infty$ and cusp points otherwise). Without cusps the wall condition reads $n\chi=0$, so $\chi=0$ and $r=1$, which gives four affine rectangular data, corresponding to the quivers $\widetilde D_4$, $\widetilde E_6$, $\widetilde E_7$, $\widetilde E_8$. Each defines an infinite family, but only the first member carries a stable pair: it does on the trivial bundle \cite[Thm.~1, \S5]{crawleyboevey2003matrices}, and the others do not (Proposition~\ref{prop:affrect}). With cusps the wall condition gives $-n\chi>0$, so the orbifold is hyperbolic, hence $-\chi \ge \frac{1}{6}$. A cusp is not a rectangle, so its $\Delta^0_p-l_p$ is at least $-1$, and the second identity gives $n \le 12r-6$ (Proposition~\ref{thm:typeA}). 

The derivation for types $B$, $C$, $D$ is similar, except that the rank identity and the excess definition differ, so that not only rectangular partitions contribute to the Euler characteristic. In particular, in type $D$ an even rectangle has a negative excess, and as a result spherical orbifolds appear. The case analysis of spherical orbifolds takes most of the work in type $D$. Theorem~\ref{thm:rankzero}, in rank $0$, is proved the same way.

The corollary concerns all leaves. The regularly stable pairs with residues in fixed classes form finitely many regular leaves of dimension $2r$, where $r$ is the rank of the residue datum (Proposition~\ref{prop:nontop}, Corollary~\ref{cor:regularfinite}), so (a) follows from Theorem~\ref{thm:stable}. Every other leaf is built from stable pairs for smaller groups: its pairs split into stable factors, and along the leaf each factor moves among the stable pairs with the same residue classes, up to a finite symmetry permuting the factors and a determinant condition for $SL(n)$ and $SO(n)$ (Proposition~\ref{prop:leafstructure}, \S\ref{sec:factors}). The ranks of the factors add up to half the dimension of the leaf, up to a shift by $g$ for $SL(n)$~\eqref{eq:leafdim}. So (b) follows from Theorem~\ref{thm:stable} applied to the factors.

\subsection{Related work}
Nilpotent residues are the most degenerate members of families in which each residue moves along a sheet \cite{balasubramanian2021masses, kydonakis2026mass}. Hitchin systems are the Seiberg--Witten geometries of class $S$ theories \cite{BDD2022}, and these families are their mass deformations. In rank one the families of these geometries are classified by Argyres, Lotito, L\"u and Martone~\cite{argyresI}. The four affine rectangular data with $n=\max_pM_p$ give the scale-invariant geometries of their list with central fibers $I_0^*$, $IV^*$, $III^*$, $II^*$. Their constraints come from physics, and neither result implies the other.

The author does not know any earlier finiteness statement for the leaves, although there are several results about residue data. In type $A$ the bound on $n$ is a weaker form of a theorem of Oshima (Remark~\ref{rem:oshima}). For $O(n)$ and $Sp(n)$ and three punctures, Simpson~\cite[Thm.~1.1]{Simpson2024} bounds $n$ in terms of the dimension of a relative character variety that is minimal for middle convolution, and Lennen~\cite[Thm.~2.19]{Lennen2026} gives a linear bound. We emphasize that our result does not assume minimality with respect to middle convolution. Moreover, the author could not find a middle convolution stated intrinsically for Hitchin systems of types $B$, $C$, $D$, although such a notion is expected. Finally, regular leaves of dimension $0$ are the analogue of the rigid local systems of Katz~\cite{Katz}, and for nilpotent residues they are absent in type $A$.

For $SL(n)$ and the trivial underlying bundle the classification and existence can be settled by results of Crawley-Boevey~\cite[Thm.~1]{crawleyboevey2003matrices}, where the existence is decided in terms of the roots of the associated quiver (Remark~\ref{rem:quiver}). The two conditions of effectiveness are among his necessary conditions, proved here on every bundle (Propositions~\ref{prop:positivity} and~\ref{prop:affrect}). For $O(n)$ and $Sp(n)$ little is known~\cite[\S1]{Lennen2026}.

\subsection*{Acknowledgments}
The author thanks Ron Donagi for his contribution to the project, his support during the preparation of this paper, and his guidance during the author's first steps in the field of algebraic geometry. The author also thanks Yegor Zenkevich, Can Kozcaz, Ilhan Ikeda, Meleknaz, Leon, Ivan, Sveta, Ilya, Daniil, Yijie and many others who made this project possible.

\subsection*{Use of AI tools}
The author used Claude (Anthropic) for AI-assisted writing, proofreading and copy editing of human-written text, and for literature search. All mathematical content, including the statements of all results and their proofs, was conceived, written and verified by the author. Every reference identified with the aid of these tools was located and checked against the original source. The author takes full responsibility for the content of this article.

\section{Residue data of stable pairs}\label{sec:stableP1}
We show that stable pairs on $\PP^1$ have effective residue data: $d_n\ge0$ up to an exception in types $B$ and $D$, and affine rectangular data carry stable pairs only for $n=\max_pM_p$. Then we deduce Theorem~\ref{thm:stable} from Theorem~\ref{thm:main} and a dimension count in positive genus.

Let $C$ be a smooth projective curve of genus $g$, $D=\sum_pz_p$ a reduced divisor of degree $d$ on $C$ and $G$ a classical group, as in the introduction. A \emph{logarithmic $G$-Higgs pair} $(E,\phi)$, or $G$-pair, is a $G$-bundle $E$ on $C$ with a section $\phi \in H^0(C,\operatorname{ad}E\otimes K(D))$ called the Higgs field. Its residue $A_p$ at $z_p$ lies in $\operatorname{ad} E|_{z_p} \cong \g$ and is defined up to conjugation. When it is nilpotent, $\lambda^p$ is its Jordan type. The underlying vector bundle has rank $n$ and degree $0$. The pair is \emph{stable} if every $\phi$-invariant subbundle $0\ne F\subsetneq E$, isotropic for $O(n)$, $SO(n)$ and $Sp(n)$, has $\deg F<0$, and \emph{semistable} if $\deg F\le0$.

In the first two subsections $C=\PP^1$, and $G$ is one of $SL(n)$, $Sp(n)$, $SO(n)$ without loss of generality. Indeed, an $O(n)$-bundle on $\PP^1$ is an $SO(n)$-bundle, as $H^1(\PP^1,\Z/2)=0$. A $GL(n)$-pair of degree $0$ with nilpotent residues is an $SL(n)$-pair: $\det E\cong\O$, and $\tr\phi\in H^0(K(D))$ has zero residues, hence vanishes.

\subsection{Stable pairs have effective residue data}
\begin{proposition}\label{prop:positivity}
    Let $\lambda^\bullet$ be the residue datum of a stable $G$-Higgs pair on $\PP^1$. Then either $d_n \ge 0$ or $G= SO(n)$, $d_n = -2$ and the pair is an orthogonal sum of an $SO(n-1)$-Higgs pair and the pair $(\O,0)$. 
\end{proposition}
\begin{proof}
The determinant $\det \phi$ vanishes to order at least $n-\rk A_p = l_p$ at the puncture $z_p$. Thus, $\det \phi$ is a global section of $K(D)^{\otimes n}(-\sum_p l_pz_p) \cong \O(d_n)$. In particular, if $\det \phi \neq 0$, then $d_n \ge 0$. 

\emph{The kernel degree.} Let $(E,\phi)$ be a pair with residue datum $\lambda^\bullet$ and $\det \phi = 0$. Put $W = \ker \phi$, a $\phi$-invariant subbundle of rank $m$. Let $I \subset E$ be a subbundle for which $I \otimes K(D)$ is the saturation of $\im \phi$, which is also $\phi$-invariant, of rank $n-m$. First, we show that $\deg W + \deg I \ge  -d_n - 2m$.

Multiplication by $\phi$ induces an injective map $\psi: E/W \hookrightarrow I \otimes K(D)$ of rank $n-m$. Its cokernel $\mathcal{T}$ is a torsion sheaf of length $h^0(\mathcal{T})=\sum_z  \ord_z \det \psi$. 

One way to compute it is locally. At the puncture $z_p$ the multiplication by $\phi$ factors as 
\[
    \phi(z_p): E|_{z_p} \rightarrow (E/W)|_{z_p} \xrightarrow{\psi(z_p)} (I\otimes K(D))|_{z_p} \rightarrow (E\otimes K(D))|_{z_p},
\]
where $\rk \psi(z_p) = \rk A_p = n-l_p$. Over a formal disk near the puncture $\psi$ can be represented by $\Psi(t) \in \operatorname{Mat}_{\rk E/W \times \rk E/W}(\C[\![t]\!])$. Its Smith normal form yields $\ord_t \det \Psi \ge (n-m) - \rk \Psi(0)$, so
\[
    \ord_{z_p} \det \psi \ge \rk E/W - \rk \psi(z_p) = (n-m) - (n-l_p)=l_p-m.
\] 

Summing over all punctures we get $h^0(\mathcal{T}) \ge \sum_p l_p -  md$. On the other hand, additivity of the Euler characteristic on $0\to E/W\to I\otimes K(D)\to\mathcal T\to0$ yields:
\[
    \begin{split}
        h^0(\mathcal{T}) &= \chi(I \otimes K(D)) - \chi(E/W) \\&= \deg I \otimes K(D) - \deg E/W \\&= \deg I + \deg W + (n-m)(d-2).
    \end{split}
\]
By comparing the two expressions of $h^0(\mathcal{T})$ and using $d_n = n(d-2) -  \sum_p l_p$ we obtain:
\[
    \deg I + \deg W \ge  -d_n + n(d-2) - md - (n-m)(d-2) = -d_n -2m.
\]

\emph{Type $A$.} The assignment $F \mapsto (E/F)^\vee$ defines a bijection between subbundles of $E$ and $E^\vee$. We define a dual pair $(E^\vee,\phi^\vee:E^\vee \rightarrow E^\vee \otimes K(D) )$ by $\phi^\vee(f):= -f \circ \phi$. Its kernel is:
\[
    \ker \phi^\vee = \{ f:f|_{\phi(E)} = 0 \} = (E/I)^\vee. 
\]
Since $\deg E = 0$, the stability of $(E,\phi)$ is equivalent to the stability of $(E^\vee, \phi^\vee)$: a subbundle is $\phi$-invariant if and only if its dual counterpart is. Notice that $\ker \phi^\vee = (E/I)^\vee$ is a $\phi^\vee$-invariant subbundle of rank $m$ and degree $\deg (E/I)^\vee = \deg I$.

Both subbundles split over $\PP^1$ into $\bigoplus_{j} \O(a_j)$, and each $\O(a_j)$ is invariant, as the Higgs field kills it. Stability of $(E,\phi)$, $(E^\vee,\phi^\vee)$ implies that none of the $\O(a_j)$ is destabilizing. Since $\deg E = 0$,  $a_j < 0$ for each $j$ and $\deg W \le -m$, $\deg I \le -m$. Together with the kernel degree bound we obtain
\[
    -d_n-2m \le \deg W + \deg I \le -2m,
\]
which implies that $d_n \ge 0$.

\emph{Degree bound for types $B$, $C$, $D$.}
Let $q$ be the invariant symmetric or symplectic form on $E$. It provides an isomorphism $q:E\cong E^\vee$, so subbundles of $E^\vee$ are identified with subbundles of $E$. The subbundle $W^\perp:= \ker (E^\vee \rightarrow W^\vee)$ has $\deg W^\perp = \deg W$. Since $q(\phi(a),w)= -q(a,\phi (w))=0$,  $\im \phi \subset W^\perp \otimes K(D)$ and both have rank $n-m$, hence their saturations agree: $I=W^\perp$, $\deg I = \deg W$.
The kernel degree bound then reads
\[
    2\deg W \ge - d_n - 2m.
\]

\emph{Type $C$.} 
Every subbundle of $W$ is killed by $\phi$, hence $\phi$-invariant and every line subbundle is isotropic since $q$ is alternating. Thus, stability gives $a_j \le -1$ for all $j$, hence $\deg W \le -m$. Combining this inequality with the degree bound above we get $d_n \ge 0$.

\emph{Types $B$ and $D$.}
Any $\O(a) \subset W$ with $a \ge 1$ would destabilize $E$ since the quadratic form restricts to $q|_{\O(a)} \in H^0(\PP^1, \O(-2a))=0$ making $\O(a)$ isotropic, hence stability forces $a \le 0$. Assume $W$ has two summands of degree $0$. Then $\O \oplus \O \subset W$ with a symmetric form $q_{\O \oplus \O}$, hence there is an isotropic line bundle $\O \subset \O \oplus \O$ which is of degree 0, hence destabilizing, a contradiction. Thus, $W$ is a direct sum of line bundles of negative degrees, except at most one:  $\deg W \le 1-m$. Applying the degree bound yields
\[
    d_n \ge -2.
\] 

In types $B$ and $D$ the partitions satisfy $l_p\equiv n\pmod 2$, so $d_n$ is even. Thus, either $d_n \ge 0$ or $d_n=-2$. For the rest of the proof we assume the latter. The degree bound then reads $\deg W \ge -m+1$. Together with the fact that $a\le 0$ for any $\O(a)\subset W$ it implies $W \cong \O(-1)^{\oplus m-1} \oplus \O$. The stability condition forces $q_{\O} \neq 0$, so we can split the bundle orthogonally: $E = \O \oplus \O^\perp$. The summand $\O$ is $\phi$-invariant since it is in the kernel, and $\O^\perp$ is $\phi$-invariant by skew-adjointness (see the argument for $I=W^\perp$ above), hence $\phi = \phi^\perp \oplus \phi|_{\O}$. The Higgs pair splits into an $SO(n-1)$-pair $(\O^\perp,\phi^\perp)$ and a trivial $SO(1)$-pair $(\O,0)$. The one-dimensional trivial Higgs field contributes a part $1$ to each partition of the associated residue datum of $(E,\phi)$. An isotropic $\phi^\perp$-invariant subbundle of $\O^\perp$ is one of $E$, so $(\O^\perp,\phi^\perp)$ is stable.
\end{proof}

\subsection{Affine rectangular data have \texorpdfstring{$n=\max_pM_p$}{n = max M}}

Let $G=SL(n)$, so that $K(D)\cong\O(d-2)$, and let $\lambda^\bullet$ be affine rectangular. Put $M=\max_pM_p$ with maximum at puncture $q$, $k_p=M/M_p$ and $n=mM$. Since $\sum_p1/M_p=d-2$, there is a section $\tau\in H^0(K(D)^M)$ with divisor $\sum_pk_pz_p$. Near $z_p$ let $t$ be a coordinate and $\phi=\Phi\,dt/t$, so that $\Phi(0)=A_p$ is the residue.

\begin{proposition}\label{prop:affrect}
    A stable $SL(n)$-Higgs pair on $\PP^1$ whose residue datum is affine rectangular has $n=\max_pM_p$.
\end{proposition}
\begin{proof}
Let $(E,\phi)$ be such a pair with $m\ge2$. We derive a contradiction.

\emph{The pair is simple.} Let $h$ be an endomorphism of $E$ commuting with $\phi$. The coefficients of its characteristic polynomial are global functions on $\PP^1$, hence constant. Let $\alpha$ be a root. Then $\ker(h-\alpha)\ne0$ and the saturation of $\im(h-\alpha)$ are $\phi$-invariant subbundles, of degrees $\deg\ker(h-\alpha)$ and at least $-\deg\ker(h-\alpha)$. By stability they cannot both be proper and non-zero, so $h=\alpha$. 

\emph{The power $\phi^M$.} For $i\ge0$ put 
\[
\cA_i=K(D)^{-i}\Big(\sum_p\Big\lfloor\frac{i}{M_p}\Big\rfloor z_p\Big),\qquad \deg\cA_i=-i(d-2)+\sum_p\Big\lfloor\frac{i}{M_p}\Big\rfloor.
\]
In each of the four cases one checks that $\deg\cA_i=0,-1,-2$ for $i=0$, $0<i<M-1$, $i=M-1$. Near $z_p$ we have $\Phi(0)^{M_p}=A_p^{M_p}=0$, so $\Phi^{M_p}$ is divisible by $t$ and $\Phi^i$ by $t^{\lfloor i/M_p\rfloor}$, so $\phi^i$ is a regular section of $\End E\otimes\cA_i^{-1}$. In particular, for $i=M$, the section $\tau$ has divisor $\sum_p k_p z_p$, so trivializes $\cA_M$, making $\phi^M/\tau$ a regular section of $\End E$ that commutes with $\phi$. The pair is simple, hence $\phi^M = c\tau$ for some $c\in\C$. 

\emph{The nilpotent case ($c=0$).} 
We construct a $\phi$-invariant subbundle out of the Jordan chain $(\phi^i s)_{i=0}^{M-1}$ of a section $s$ of $E$ with $s(z_q)\in\ker A_q$. The space $H$ of such sections has dimension at least $m$, since $h^0(E)\ge\chi(E)=n$ and the condition is $n-m$ linear equations. As $A_qs(z_q)=0$, the section $\phi s$ vanishes at $z_q$, and so does $\phi^is$ for $i\ge1$. So $\phi^is$ is a map of bundles $N_i\to E$, where
\[
N_0=\O,\qquad N_i=\cA_i(z_q)\quad(0<i<M),
\]
and $\deg N_i=0$ for $i<M-1$, $\deg N_{M-1}=-1$. The Jordan chain yields a map $\nu(s)\colon\bigoplus_{i<M}N_i\to E$. Its saturated image $F_s$ is $\phi$-invariant, since $N_i\subset N_{i+1}\otimes K(D)$ and $\phi^M=0$, and it is non-zero for $s\ne0$.

Assume $\phi^{M-1}s =0$ for some $s\ne0$ in $H$.  As $\deg N_i=0$ for $i <M-1$, the Jordan chain defines a map $\O^{M-1} \rightarrow E$. The image of $\O^{M-1}$ is globally generated, so $\deg F_s \ge 0$, and $\rk F_s\le M-1<n$, which contradicts stability. Thus, $\phi^{M-1}s \neq 0$ for every $s\neq 0$ in $H$.  Moreover, $s, \phi s, \dots, \phi^{M-1}s$ are independent at a general point, since there they form a Jordan chain of $\phi$. So $\rk F_s=M$ (a proper subbundle for $m\ge 2$), and the degree of $F_s$ is bounded by
\[ 
    \deg F_s \ge \sum_{i<M} \deg N_i = -1.
\]
If $\nu(s)$ is not injective on some fiber, its image is not saturated there, so $\deg F_s \ge 0$. We find $s$ for which injectivity fails at $z_q$. 

Let $e_0$ and $e_{M-1}$ generate the fibers of $N_0$ and $N_{M-1}$ at $z_q$. Their images under $\nu(s)$ are the vectors $\nu_0(s)=s(z_q)$ and $\nu_{M-1}(s)=(\phi^{M-1}s/t)(z_q)$. It suffices to find $s\neq 0$ for which $\nu_0(s)$ and $\nu_{M-1}(s)$ are proportional: then $\nu(s)$ is not injective at $z_q$, and stability is violated. Both lie in $\ker A_q$: the first as $s\in H$, the second because $\phi^Ms=0$. Since $\dim H \ge m$, taking $m$ independent sections we see that $\nu_0(s)$ and $\nu_{M-1}(s)$, which are linear in $s$, define two maps $\nu_0$, $\nu_{M-1}$ from an $m$-dimensional subspace of $H$ to $\ker A_q$, which also has dimension $m$. Since $\det (a \nu_0 + b \nu_{M-1})$ is a binary form of degree $m$ in $(a,b)$, it vanishes for some $[a:b]$, and then $a \nu_0(s) + b \nu_{M-1}(s)=0$ for some $s\neq 0$ in this subspace. Thus, the map $\nu(s)$ is not injective at $z_q$, and we arrive at a contradiction: $\deg F_s\ge0$ with $\rk F_s=M<n$.

\emph{The semisimple case ($c\ne0$).} Since $\lfloor i/M_p\rfloor+\lfloor i'/M_p\rfloor\le\lfloor (i+i')/M_p\rfloor$ and $\tau$ trivializes $\cA_M$,
\[
\cA=\bigoplus_{i<M}\cA_i\,y^i,\qquad y^M=c\tau,
\]
is a sheaf of commutative $\O$-algebras, locally free of rank $M$, and $E$ becomes an $\cA$-module, with $y$ acting by $\phi$, the latter being a section of $\End E \otimes \cA_1^{-1}$. 

Let $\pi\colon \tilde C=\Spec \cA \rightarrow \PP^1$. The morphism is finite and flat of degree $M$, and the curve $\tilde C$ is integral, as the polynomial $y^M-c\tau$ is irreducible by the Eisenstein criterion at $z_q$. Away from the punctures $y^M = c\tau \neq 0$, so $\tilde C$ is étale over $\PP^1$ there.  

We claim that $\tilde C$ is smooth of genus one. Near $z_p$ write $\tau = u_p t^{k_p} (dt/t)^M$, where $dt/t$ is the trivialization of $K(D)$ and $u_p(0) \neq 0$. By the same trivialization we regard $y$ as a function. The local generators $y^i / t^{\lfloor i/M_p \rfloor}$, $i < M$, of $\cA$ at $z_p$ are the monomials $y^a \theta^b_p$, $a < M_p$, $b < k_p$, in $\theta_p=y^{M_p}/t$, satisfying the relations
\[
    \theta_p^{k_p} = cu_p, \qquad y^{M_p} = t\theta_p.
\]
Locally on $\Spec \C[\![t]\!][\theta_p,y]$ the first equation cuts out a smooth surface for $c \neq 0$ and the second equation defines a smooth curve for $\theta_p \neq 0$ on this surface, hence $\tilde C$ is smooth. The curve $\tilde C$ is the normalization of the spectral curve $y^M=c\tau$ of $\phi$, while the zero scheme of the characteristic polynomial $(y^M-c\tau)^m$ of $\phi$ is singular and non-reduced. Moreover, $\tilde C$ has genus one:
\[
\chi(\O_{\tilde C})=\sum_{i<M}\chi(\cA_i)=\sum_{i<M}(1+\deg\cA_i)=1+0\cdot(M-2)-1=0 .
\]
As $\cA$ is a domain finite over $\O$, every non-zero local section of $\cA$ divides a non-zero function on $\PP^1$. So $E$, being torsion-free over $\O$, is torsion-free over $\cA$. Hence there is a vector bundle $F$ on $\tilde C$ satisfying $\pi_* F = E$. It has rank $m\ge 2$ and $\chi(F) = \chi(E)=mM$. A stable bundle on an elliptic curve has coprime rank and degree~\cite[Appendix~A]{Tu1993}, so $F$ is not stable. Let $F'$ be a destabilizing subbundle: $0<\rk F'<m$ and $\deg F'\ge M\rk F'$. Then $\pi_*F' \subset E$ is an $\cA$-subbundle (hence $\phi$-invariant) of rank $M \rk F' < mM = n$ (hence proper). Its degree is 
\[
    \deg\pi_*F'=\chi(\pi_*F')-M\rk F'=\chi(F')-M\rk F'=\deg F'-M\rk F'\ge0.
\]
Thus, $(E,\phi)$ is not stable, a contradiction.
\end{proof}

\begin{remark}[Star-shaped quivers]\label{rem:quiver}
    Let $\lambda^\bullet$ be a residue datum. The Crawley-Boevey dictionary~\cite[\S1]{crawleyboevey2003matrices} assigns to it the star-shaped quiver with $d$ arms and the dimension vector $\gamma$ with $\gamma_0=n$ at the center and $\gamma_{p,j}=n-\lambda^\vee_{p,1}-\dots-\lambda^\vee_{p,j}$ on the $p$-th arm. The quiver's symmetric form with $(e_i,e_i)=2$ and $(e_i,e_j)=-1$ for adjacent vertices gives the following weights of the dimension vector
    \[
        (\gamma,e_0)=-d_n,\qquad(\gamma,e_{p,j})=\lambda^\vee_{p,j+1}-\lambda^\vee_{p,j}\le0 ,
    \]
    and in type $A$ the rank is $r=1-\frac12(\gamma,\gamma)$. So $d_n\ge0$ if and only if $\gamma$ lies in the fundamental region, the set of non-zero dimension vectors with connected support and $(\gamma,e_i)\le0$ for all $i$ \cite[\S1.3]{Kac1980}. The wall condition $d_n=0$ says that $\gamma$ is on the wall $(\gamma,e_0)=0$ of the fundamental region.

    For a tuple of rectangles $\lambda^p=[M_p^{\,n/M_p}]$ the arms have $M_p-1$ vertices, and the quiver is of finite, affine or indefinite type when $\sum_p(1-1/M_p)$ is less than, equal to or greater than $2$. These are the spherical, Euclidean and hyperbolic cases of Section~\ref{sec:orbifold}. The affine rectangular data are the affine case: the quiver is $\widetilde D_4$, $\widetilde E_6$, $\widetilde E_7$ or $\widetilde E_8$, and $\gamma=m\delta$ is a multiple of its minimal imaginary root, with $m=n/\max_pM_p$. Effectiveness keeps only $m=1$.
\end{remark}

\subsection{Proof of \texorpdfstring{Theorem~\ref{thm:stable}}{Theorem A}}\label{sec:proofA}
\begin{proof}[Proof of Theorem~\ref{thm:stable}]
Let $(E,\phi)$ be a stable $G$-pair on a curve of genus $g$, with nilpotent residues of Jordan types $\lambda^\bullet=(\lambda^p)_{p=1}^d$ at its $d$ poles, and of rank $r\ge1$, so that
\[
2r=(2g-2)\dim G+\sum_p\dim\lambda^p+2\dim Z(G).
\]
Then $\dim G\ge1$, as otherwise every term vanishes.

Let $g\ge1$. Every term is non-negative. A non-zero nilpotent orbit has dimension at least $\max(2,n/2)$. Indeed, it lies in $[\g,\g]$, which is $\mathfrak{sl}(n)$, $\mathfrak{sp}(n)$ or $\mathfrak{so}(n)$, and has dimension at least $2h^\vee-2$ \cite[Thm.~1]{wang1999dimension}, where the dual Coxeter number $h^\vee$ is $n$, $n/2+1$, $n-2$ for these algebras, the last for $n\ge5$, while $\mathfrak{so}(3)\cong\mathfrak{sl}(2)$ and $\mathfrak{so}(4)\cong\mathfrak{sl}(2)\oplus\mathfrak{sl}(2)$. So $2r\ge d\max(2,n/2)$, hence $d\le r$, and $n\le4r$ if $d\ge1$. If $d=0$ and $g\ge2$, then $\dim G\le r$, and $n\le4\dim G\le4r$, as $\dim G\ge\max(1,n(n-1)/2)$. If $d=0$ and $g=1$, then $r=\dim Z(G)$, so $G=GL(n)$ and $r=1$. As $K\cong\O$, the trace-free part of $\phi$ is a section of $\End E$ commuting with $\phi$, so it is an infinitesimal automorphism of the pair and vanishes \cite[Prop.~2.14]{garciaprada2009hitchin}. Then $E$ is a stable bundle of degree $0$ on an elliptic curve, which has rank $1$ \cite[Thm.~5]{Atiyah1957}. So $n\le4r$ in every case. For the genus, $(2g-2)\dim G\le2r$ gives $g\le1+r/\dim G\le r+1$.

Let $g=0$. Then $G$ is $SL(n)$, $Sp(n)$ or $SO(n)$, as above, with the same rank. Here $n\ge3$ for $SO(n)$, as $\mathfrak{so}(n)$ with $n\le2$ has no non-zero nilpotent elements, and then $2r=-2\dim G\le0$. The residue datum is effective by Propositions~\ref{prop:positivity} and~\ref{prop:affrect}, so Theorem~\ref{thm:main}, applied in case (e) to the datum for $SO(n-1)$, gives $n\le40r+721$ and $d\le2n+4r$.

So $n\le40r+721$, $g\le r+1$ and $d\le2n+4r$ in all cases. For given $n$ and $d$ there are finitely many residue data.
\end{proof}

\section{Symplectic leaves}\label{sec:leaves}
We show that the leaf through a regularly stable pair is open in its \emph{residue locus}, the set of pairs in $\mathcal M_G$ with residues in the same orbits, and has dimension $2r$, where $r$ is the rank of its residue datum. Every other leaf is a finite quotient of an open subset of a product of residue loci of stable pairs for smaller groups, up to a determinant condition for $SL(n)$ and $SO(n)$. With Theorem~\ref{thm:stable}, this gives the corollary.

\subsection{The moduli space and its leaves}
For a reductive group $G$, a pair is semistable if $\deg E_P(\chi)\le0$ for every $\phi$-compatible reduction $E_P$ to a proper parabolic subgroup $P$ and every $P$-dominant character $\chi$, and stable if these inequalities are strict \cite[Def.~3.20]{decataldo2025ngo}. For the classical groups this is the definition of Section~\ref{sec:stableP1}, as for bundles \cite[Rem.~3.1]{ramanathan1975stable}, \cite[Thms.~4.2, 4.4]{garciaprada2009hitchin}. A semistable pair is \emph{polystable} if every $\phi$-compatible reduction $E_P$ to a proper parabolic subgroup $P$ with $\deg E_P(\chi)=0$ for a strictly $P$-dominant character $\chi$ reduces further to a Levi subgroup $L\subset P$, with $\phi$ a Higgs field of the $L$-bundle \cite[Def.~2.9]{garciaprada2009hitchin}. For a classical group this says that a $\phi$-invariant isotropic subbundle of degree $0$ splits off. A stable pair has no infinitesimal automorphisms outside the center: a section of $\operatorname{ad}E$ commuting with $\phi$ is central \cite[Prop.~2.14]{garciaprada2009hitchin}. In particular its automorphism group is finite modulo $Z(G)$.

Let $\mathcal M_G=\mathcal M_G(C,D)$ be the moduli space of semistable logarithmic $G$-Higgs pairs, the target of the moduli map from the stack of semistable pairs \cite[Thm.~A.5]{decataldo2025ngo}. A pair is polystable exactly when it is closed in its fiber of the moduli map. A closed pair comes from a stable pair for a Levi subgroup \cite[Lemma~3.26]{decataldo2025ngo}, hence is polystable \cite[Thm.~2.24]{garciaprada2009hitchin}. Conversely, a polystable pair degenerates to the closed point of its fiber \cite[Prop.~9.1]{alper2013good} along such a reduction \cite[Lemma~3.24]{AHLH2023}, \cite[Prop.~4.32]{fernandezherrero2023meromorphic}, and this degeneration is trivial by polystability. So the points of $\mathcal M_G$ are the polystable pairs.

For $O(k)$, fix a quadratic line $\ell$. Orthogonal Higgs pairs with a chosen determinant isometry $\det E\simeq\ell$ are Higgs pairs for $SO(\ell\oplus\O^{k-1})$, which splits over the unit-frame cover of $\ell$. Orthogonal and $GL(k)$-semistability agree because the maximal destabilizing Higgs subbundle is isotropic. Semistability can be checked on the cover because that subbundle descends by uniqueness. In characteristic zero this gives a good moduli space $M_\ell$ \cite[Lemma~5.19 and Prop.~5.20]{decataldo2025ngo}, \cite[Prop.~5.1.4]{alper2014adequate}. For $k=2$ use degree zero, since both isotropic line summands are invariant. In a family over $S$, the double cover of determinant isometries is trivial on each geometric fiber of $C\times S\to S$, so it descends to a $\mu_2$-torsor over $S$ \cite[Tag~0C0J]{stacks-project}. That component therefore has good moduli space $M_\ell/\mu_2$ by exactness of invariants.

The moduli space $\mathcal M_G$ is a Poisson variety by reduction of framed pairs \cite[\S6]{markman1994spectral}, see \cite[Thm.~8.5]{markman1994spectral}, \cite[Thm.~4.6.3]{bottacin1995symplectic} for vector bundles, \cite[\S\S3.4--3.5]{dalakov2016meromorphic} for simple $G$ and \cite[\S1, after Thm.~F]{decataldo2025ngo} for reductive $G$.

We recall the construction. Let us identify $\g$ and $\g^\vee$ by an invariant form. For a pair $(E,\phi)$ let $K^\bullet$ be the complex $\operatorname{ad}E\to\operatorname{ad}E\otimes K(D)$, $u\mapsto[u,\phi]$, in degrees $-1$ and $0$. Without loss of generality assume $D\ne\emptyset$: a pair without poles is regarded as a pair with zero residue at one point. A \emph{framed pair} is a pair with a trivialization of $E|_D$, and the group $\mathcal G=\prod_{p\in D}G$, one copy of $G$ for each point of $D$, acts on the framings. Let $X$ be the moduli space of framed semistable pairs. A framed semistable pair has no automorphisms \cite[Thm.~3.1, Ex.~4.3]{fernandezherrero2023automorphisms} and $\mathbb H^1(K^\bullet)=0$ \cite[Prop.~5.5]{fernandezherrero2023automorphisms}, therefore $X$ is smooth. The quotient $X/\mathcal G$ is the stack of semistable pairs, and the projection $\pi\colon X\to\mathcal M_G=X/\!/\mathcal G$ is affine by \cite[Prop.~5.4]{fernandezherrero2023automorphisms}, whose proof applies with framings at $D$ in place of one point. Since $X$ is open in the cotangent stack of the stack of framed $G$-bundles, it is symplectic \cite[Thm.~2.2]{calaque2019shifted}, and $\mathcal G$ acts with moment map $\mu\colon X\to\g_D=\bigoplus_p\g$, where the residues are read in the framing \cite[Prop.~6.12]{markman1994spectral}, \cite[\S3.5]{dalakov2016meromorphic}, see also \cite[Thms.~5.4, 5.5]{biswas2020framed} for $g\ge1$. The Poisson structure of $\mathcal M_G$ is the bracket of $\mathcal G$-invariant functions on open $\mathcal G$-saturated subsets of $X$, that is, of functions on open subsets of $\mathcal M_G$, as in \cite[Cor.~7.15]{markman1994spectral}.

Let $x\in X$ lie over a pair $(E,\phi)$. An element of $\mathcal G$ fixes $x$ exactly when it is the restriction to $D$, read in the framing, of an automorphism of $(E,\phi)$, which is unique as framed pairs have no automorphisms. So the stabilizer of $x$ is $\Aut(E,\phi)$. The orbit of $x$ is closed exactly when the pair is a closed point of the stack $X/\mathcal G$, that is, when it is polystable. The tangent space of $X$ at $x$ modulo the $\mathcal G$-orbit is the space $\mathbb H^0(K^\bullet)$ of first-order deformations of the pair. As $d\mu_x$ maps the tangent space of the orbit onto $\bigoplus_p[\g,\mu_p(x)]$, it induces a map
\[
\mathbb H^0(K^\bullet)\longrightarrow\bigoplus_p\g/[\g,\mu_p(x)]=\mathbb H^0(K^\bullet|_D),
\]
the restriction to $D$.

Since $\mathcal M_G$ is not smooth in general, leaves are taken in the sense of \cite[\S3.5]{BrownGordon2003}. For a function $f$ on an open subset of $\mathcal M_G$, pulled back to $X$, the Hamiltonian field $v_f$ commutes with $\mathcal G$ and preserves $\mu$, and its integral curves cover those of $f$ on $\mathcal M_G$. A leaf is the set reached along such curves.

\subsection{Leaves are open in residue loci}

The automorphism group $H$ of a polystable pair $(E,\phi)$ is reductive \cite[Rem.~3.2(2)]{fernandezherrero2023automorphisms}. For $z\in C$, restriction to the fiber $E_z$, read in a frame, embeds $H$ in $G$ \cite[Thm.~3.1]{fernandezherrero2023automorphisms}, and the embedding is defined up to conjugation. Its conjugacy class is locally constant in $z$, as $H^1(H,\g)=0$ for reductive $H$, and hence constant, as $C$ is connected. Fix an embedding $H\subset G$ in this class. The frames of $E$ on which $H$ acts through it form a reduction $E_L$ of $E$ to $L=Z_G(H)$, and $\phi$, which commutes with $H$, is a Higgs field on $E_L$.

A frame of $E_L$ at the points of $D$ is a framing of $(E,\phi)$. In it, the stabilizer of the framed pair in $\mathcal G$, the restriction of $\Aut(E,\phi)$ to $D$, is the image of $H\subset G$ under the diagonal embedding $G\subset\mathcal G$. We regard $G$ as this diagonal subgroup of $\mathcal G$, so that the stabilizer is $H$. By construction $\operatorname{ad}E_L=(\operatorname{ad}E)^H$. As $Z_G(L)$ commutes with $L$, it acts on $(E_L,\phi)$ by automorphisms, so $Z_G(L)\subset H\subset Z_G(Z_G(H))=Z_G(L)$. Hence $H=Z_G(L)$ and $Z(H)=H\cap L=Z(L)$. As $H\subset Z_G(L)$, it acts on every $L$-pair, so an $L$-pair is the same as a $G$-pair with an action of $H$ which, in suitable frames, is the embedding $H\subset G$. Let $K^\bullet_L=(K^\bullet)^H$.

Let $N=N_G(H)$. An element $\nu\in N$ normalizes $L$, and changing the structure group of an $L$-pair by the automorphism $\operatorname{Ad}\nu$ of $L$ gives an $L$-pair whose $G$-pair is isomorphic to the original one. Elements of $L$ act on $L$ by inner automorphisms, which give isomorphic $L$-pairs, and elements of $H$ act on $L$ trivially. So the group $\Gamma=N/HL$ acts on the $L$-pairs. Two reductions to $L$ of a pair with automorphism group $H$ differ by an element of $N$, and by an automorphism exactly when it lies in $HL$. The group $\Gamma$ is finite, as $N$ and $HL$ have the same Lie algebra: that of $N$ is the preimage in $\g$ of $(\g/\hh)^H$, and $(\g/\hh)^H=(\mathfrak l+\hh)/\hh$, since $H$ is reductive and $\g^H=\mathfrak l$. Call an $L$-pair \emph{of symmetry $H$} if its $G$-pair is polystable with automorphism group exactly $H$, and let $\mathcal M_{(H)}\subset\mathcal M_G$ be the locus of pairs of \emph{orbit type $(H)$}, that is, with automorphism group conjugate to $H$ \cite[Ex.~1.2, \S3]{SjamaarLerman1991}.

\begin{setting}\label{set:polystable}
Let $(E,\phi)$ be a polystable pair with automorphism group $H\subset G$ and reduction $E_L$ to $L=Z_G(H)$, as above. We frame $(E,\phi)$ by a frame of $E_L$ at $D$, and let $A_p$ be its residues in this frame. Let $\Sigma$ be the leaf through $(E,\phi)$.
\end{setting}

\begin{proposition}\label{prop:nontop}
In Setting~\ref{set:polystable}, $\Sigma$ lies in $\mathcal M_{(H)}$. It is a smooth open subset of the locus $R$ of $L$-pairs with residues $L$-conjugate to the $A_p$, and
\[
\dim\Sigma=(2g-2)\dim L+\sum_p\dim(L\cdot A_p)+2\dim Z(L).
\]
\end{proposition}
\begin{proof}
For vector bundles and regularly stable pairs this is \cite[Rem.~8.9]{markman1994spectral}. Let $x\in X$ be the framed pair $(E,\phi)$, with the framing of Setting~\ref{set:polystable}, so that its stabilizer is $H$. As $(E,\phi)$ is polystable, the orbit of $x$ is closed. Choose an affine neighborhood $W\subset\mathcal M_G$ of $\pi(x)$. As $\pi$ is affine, $X_W=\pi^{-1}(W)$ is affine. By \cite[\S III.1]{luna1973slices} there is a smooth affine $H$-stable locally closed subvariety $S\ni x$ of $X_W$ with $\mathcal G\times^HS\cong X_W\times_W(S/\!/H)$ and $S/\!/H\to W$ \'etale. So the map $\mathcal G\times^HS\to X_W$ is \'etale, hence $T_sX=T_s(\mathcal G s)\oplus T_sS$ for $s\in S^H$, where $T_s(\mathcal G s)$ is the tangent space of the $\mathcal G$-orbit, and the map preserves stabilizers and matches closed orbits: a point $s\in S$ has stabilizer $\operatorname{Stab}_H(s)$ in $\mathcal G$, and its $\mathcal G$-orbit is closed exactly when its $H$-orbit is. The image of $S/\!/H\to W$ is open, and shrinking $W$ to an affine neighborhood of $\pi(x)$ in it, and $S$ to the preimage, we may assume that $S/\!/H\to W$ is also surjective.

The points of $S^H$ give exactly the $L$-pairs in $W$. Indeed, a point of $S^H$ has stabilizer $H$ and a closed orbit, so its pair is polystable with automorphism group $H$, and its framing lies in the reduction to $L$, as $H$ acts on it through $H\subset G$. Conversely, a pair in $W$ is $\pi(s)$ for a point $s\in S$ with closed $H$-orbit. If its automorphism group contains a conjugate of $H$, for instance if it is an $L$-pair, then so does $\operatorname{Stab}_H(s)$, so $\operatorname{Stab}_H(s)=H$, by dimension and number of components, that is, $s\in S^H$. The tangent spaces of $S^H$ are $\mathbb H^0(K^\bullet)^H=\mathbb H^0(K^\bullet_L)$, for the complexes of the pair at the point, as taking $H$-invariants is exact for reductive $H$.

Let $s\in S^H$. As $\mu$ is equivariant and $H$ fixes $s$, $\mu(s)\in(\g_D)^H=\mathfrak l_D=\bigoplus_p\mathfrak l$. The values at $s$ of the fields $v_f$ span, modulo $T_s(\mathcal G s)$, the space
\[
V_s=\ker\Bigl(\mathbb H^0(K^\bullet_L)\longrightarrow\bigoplus_p\mathfrak l/[\mathfrak l,\mu_p(s)]\Bigr).
\]
Indeed, as $d\mu_s$ maps $T_s(\mathcal G s)$ onto $\bigoplus_p[\g,\mu_p(s)]$, it induces the restriction map $\mathbb H^0(K^\bullet)\to\bigoplus_p\g/[\g,\mu_p(s)]$ to $D$, and the image of $\ker d\mu_s$ in $\mathbb H^0(K^\bullet)=T_sX/T_s(\mathcal G s)$ is its kernel. Its $H$-invariant part is $V_s$, as $\mu_p(s)\in\mathfrak l=\g^H$. So it suffices that the values $v_f(s)$ are the vectors of $(\ker d\mu_s)^H$, and they lie in it, as $v_f$ preserves $\mu$ and commutes with $\mathcal G$, and $H$ fixes $s$. Conversely, as the symplectic form $\omega$ of $X$ satisfies $\omega(\xi\cdot s,v)=\langle d\mu_s v,\xi\rangle$ for $\xi\in\g_D$ and $v\in T_sX$, it identifies $(\ker d\mu_s)^H$ with the $H$-invariant covectors vanishing on $T_s(\mathcal G s)$, that is, with $(T_s^*S)^H$, by the splitting of $T_sX$. Every $H$-invariant covector on $T_sS$ is the differential at $s$ of an $H$-invariant function on $S$, as the projection of the maximal ideal $\mathfrak m_s$ of $s$ in $\mathbb C[S]$ onto $\mathfrak m_s/\mathfrak m_s^2=T_s^*S$ stays surjective on $H$-invariants. Such a function lives on $S/\!/H$, and, as $S/\!/H\to W$ is \'etale, its differential at $s$ is that of a function $f$ on $W$, pulled back to $X$. Then $v_f(s)$ is the corresponding vector of $(\ker d\mu_s)^H$. Compare \cite[Prop.~3.1]{SjamaarLerman1991}, \cite[Prop.~4.8]{Martino2008}.

Let $\Lambda=\{s\in S^H:\mu(s)\in\prod_pL\cdot A_p\}$, a locally closed subvariety of $S^H$. After shrinking $S$ and $W$, the preimage of $R$ in $S/\!/H$ is $\Lambda$, so $\pi$ maps $\Lambda$ \'etale onto $R\cap W$. Indeed, a point $s\in S^H$ lies over $R$ exactly when $\mu(s)\in\prod_pL\cdot\operatorname{Ad}(\nu)A_p$ for some $\nu\in N$, as two reductions to $L$ of its pair differ by an element of $N$. As $\Gamma=N/HL$ is finite and $\operatorname{Ad}(\nu)$ preserves $\mathfrak l$, these are finitely many orbits of $L_D=\prod_pL$ of the same dimension, so $\mu(x)$ lies in the closure of none of them except its own orbit $\prod_pL\cdot A_p$. It remains to shrink $S/\!/H$ to an affine neighborhood of $x$ whose points in $S^H$ have $\mu$ outside the closures of the others, and then $W$ and $S$ as before.

The variety $\Lambda$ is smooth with tangent spaces $V_s$. Indeed, $\mathbb H^1(K^\bullet_L)=\mathbb H^1(K^\bullet)^H=0$ \cite[Prop.~5.5]{fernandezherrero2023automorphisms}. So the cokernel of the map defining $V_s$ is $\mathbb H^1(K^\bullet_L(-D))\cong\mathbb H^{-1}(K^\bullet_L)^\vee$, where $K^\bullet_L(-D)$ is $K^\bullet_L$ twisted by $\O(-D)$, and $\mathbb H^{-1}(K^\bullet_L)=\hh^H$ is the Lie algebra of $Z(H)=Z(L)$, of dimension $\dim Z(L)$, as $s$ has stabilizer $H$. By the residue theorem $\mu(S^H)$ lies in the orthogonal in $\mathfrak l_D$ of the Lie algebra of $Z(L)$, embedded diagonally, a subspace of codimension $\dim Z(L)$ which contains the $L_D$-orbits of its points. So $\mu|_{S^H}$ is transversal, within this subspace, to these orbits. Hence $\Lambda$ is smooth with tangent spaces $V_s$, and $R\cap W$, onto which it maps \'etale, is smooth with tangent spaces isomorphic to the $V_s$. By Riemann--Roch, as $\operatorname{ad}E_L$ has degree $0$, the Euler characteristic of $K^\bullet_L$ is $(2g-2+d)\dim L$, so $\dim\mathbb H^0(K^\bullet_L)=(2g-2+d)\dim L+\dim Z(L)$, and, as $\dim\mathfrak l/[\mathfrak l,A_p]=\dim L-\dim(L\cdot A_p)$,
\[
\dim V_x=\dim\mathbb H^0(K^\bullet_L)-\sum_p\dim\mathfrak l/[\mathfrak l,A_p]+\dim Z(L)=(2g-2)\dim L+\sum_p\dim(L\cdot A_p)+2\dim Z(L).
\]

We show that $\Sigma\subset\mathcal M_{(H)}$ and that $\Sigma$ is open in $R$. The flows of the fields $v_f$ commute with $\mathcal G$ and preserve $\mu$, so they preserve stabilizers and closed orbits. Lifting chains of integral curves to $X$, starting at $x$, every point of the leaf is $\pi(y)$ for a point $y$ with closed orbit, stabilizer $H$ and $\mu(y)=\mu(x)$. So, as for the points of $S^H$, its pair has automorphism group $H$ and lies in $R$. As $\pi$ maps $\Lambda$ \'etale onto $R\cap W$, and at each $s\in\Lambda$ the values of the fields $v_f$ span $T_s\Lambda=V_s$ modulo $T_s(\mathcal G s)$, the fields are tangent to $R\cap W$ and span its tangent spaces. So the connected component of $R\cap W$ through $(E,\phi)$ lies in $\Sigma$. Every point of $\Sigma$ satisfies the hypotheses with the same $H$, $L$ and $A_p$, so $\Sigma$ is open in $R$, and smooth of dimension $\dim V_x$.
\end{proof}

\begin{corollary}\label{cor:regularfinite}
For a fixed group $G$ and fixed residue classes, the regularly stable pairs with these residues form a locally closed subvariety of $\mathcal M_G$, and the regular leaves through them are its connected components. In particular they are finitely many.
\end{corollary}
\begin{proof}
The regularly stable pairs form an open subset of $\mathcal M_G$, and the pairs with residues in fixed classes a locally closed one, so their intersection $R^\circ$ is a locally closed subvariety. By Proposition~\ref{prop:nontop} with $H=Z(G)$ and $L=G$, a regular leaf consists of regularly stable pairs and is open in $R$, hence in $R^\circ$. So $R^\circ$ is a disjoint union of regular leaves, each open, hence also closed, in $R^\circ$, so the regular leaves are the connected components of $R^\circ$, which are finitely many.
\end{proof}

\begin{proposition}\label{prop:leafstructure}
In Setting~\ref{set:polystable}, let $U$ be the component through $(E_L,\phi)$ of the $L$-pairs of symmetry $H$ with residues in $\prod_pL\cdot A_p$, and $\Gamma_0$ its stabilizer in $\Gamma$. Then taking the $G$-pair is a Galois \'etale cover $U\to\Sigma$ with group $\Gamma_0$.
\end{proposition}
\begin{proof}
By Proposition~\ref{prop:nontop}, every leaf in $R\cap\mathcal M_{(H)}$ is open in $R$, so these leaves are the connected components of $R\cap\mathcal M_{(H)}$, and $\Sigma$ is one of them, compare \cite[Thm.~2.1]{SjamaarLerman1991} and \cite[Thm.~1.3, Prop.~4.9]{Martino2008}. Two reductions to $L$ of a pair with automorphism group $H$ differ by a unique element of $\Gamma$, so $\Gamma$ acts freely on the $L$-pairs of symmetry $H$, with quotient $\mathcal M_{(H)}$. The quotient map is \'etale, as near a pair of symmetry $H$ both spaces are \'etale-locally $S^H$: in the proof of Proposition~\ref{prop:nontop}, the points of $S^H$ are the $L$-pairs of symmetry $H$ in $W$, and $S^H$ is the preimage of $\mathcal M_{(H)}\cap W$ under the \'etale map $S/\!/H\to W$. The preimage of $R\cap\mathcal M_{(H)}$ is the union of the $\Gamma$-translates of the $L$-pairs of symmetry $H$ with residues in $\prod_pL\cdot A_p$. So the preimage of $\Sigma$ is a union of components of it, permuted transitively by $\Gamma$, and $U\to\Sigma$ is the quotient of one of them by its stabilizer $\Gamma_0$.
\end{proof}

\subsection{Leaves are controlled by their stable factors}\label{sec:factors}

In Setting~\ref{set:polystable}, the group $H$ acts on $E$ by automorphisms of the pair, on every fiber through the same representation. Its isotypic decomposition splits $E=\bigoplus_iE_i\otimes V_i$, where the $V_i$ are the distinct irreducible representations of $H$ that occur, of dimensions $m_i$, and $E_i=\Hom_H(V_i,E)$ are vector bundles, with $k_i=\rk E_i$. As $\phi$ commutes with $H$, it induces Higgs fields $\phi_i$ on the $E_i$. Each $E_i\otimes V_i$ is a $\phi$-invariant direct summand of the polystable pair $(E,\phi)$ of degree $0$, so $\deg E_i=0$. By Schur's lemma, as in the proof of \cite[Thm.~6.1.3]{collingwood1993nilpotent}, $L=G\cap\prod_iG_i$, where $G_i$ is $GL(k_i)$, $O(k_i)$ or $Sp(k_i)$. For $O(n)$, $SO(n)$ and $Sp(n)$ it is $O(k_i)$ or $Sp(k_i)$ when $V_i\cong V_i^\vee$, according to the form that $E_i$ inherits. It is $GL(k_i)$ otherwise, and the factors of $V_i$ and $V_i^\vee$ count as one. So an $L$-pair is a tuple of $G_i$-pairs $(E_i,\phi_i)$, its \emph{factors}, subject for $SL(n)$ to $\det E\cong\O$ and $\tr\phi=0$, that is $\bigotimes_i(\det E_i)^{m_i}\cong\O$ and $\sum_im_i\tr\phi_i=0$, and with an orientation of $E$ for $SO(n)$. An element $\nu\in N$ maps the isotypic component of $V_i$ to that of $V_i\circ\operatorname{Ad}\nu^{-1}$, so $\Gamma$ acts on $L$-pairs by permuting the factors and, for $O(n)$, $SO(n)$ and $Sp(n)$, possibly replacing a $GL$-factor by its dual. The factors of an $L$-pair of symmetry $H$ are stable: if a factor had a $\phi$-invariant subbundle of degree $0$, isotropic for $G_i\ne GL$, it would split off, and scaling it and the summand paired with it by $t$ and $t^{-1}$ would give automorphisms of the $G$-pair outside $H$.

Let $A_{p,i}$ be the residues of $\phi_i$, so that $\dim L\cdot A_p=\sum_i (\dim G_i\cdot A_{p,i})$, and let $r_i$, the rank of the factor, be given by
\[
2r_i=(2g-2)\dim G_i+\sum_p\dim(G_i\cdot A_{p,i})+2\dim Z(G_i).
\]

A pair that is stable as a $GL$-pair has only scalar automorphisms, so it is regularly stable. If $(E_i,\phi_i)$ is regularly stable, then by Proposition~\ref{prop:nontop} for $G_i$ its residue locus is smooth at it, of dimension $2r_i$. For a stable factor let $R_i$ be the connected component through $(E_i,\phi_i)$ of its residue locus as a stable $G_i$-pair, that is, of the stable $G_i$-pairs on $(C,D)$ with residues in the orbits $G_i\cdot A_{p,i}$. For $GL(n)$, $O(n)$ and $Sp(n)$, $L=\prod_iG_i$, and for $SO(n)$ it has index at most $2$ in $\prod_iG_i$, so $\dim L=\sum_i\dim G_i$ and $\dim Z(L)=\sum_i\dim Z(G_i)$. For $G=SL(n)$ the determinant condition removes one dimension from the group and one from its center: $\dim L=\sum_i\dim G_i-1$ and $\dim Z(L)=\sum_i\dim Z(G_i)-1$. So, by Proposition~\ref{prop:nontop}, $\Sigma$ has dimension
\begin{equation}\label{eq:leafdim}
\dim\Sigma=\begin{cases}2\sum_ir_i-2g, & G=SL(n),\\ 2\sum_ir_i, & \text{otherwise}.\end{cases}
\end{equation}

\begin{proposition}\label{prop:factors}
A stable $O(k)$- or $Sp(k)$-pair is an orthogonal sum of pairwise non-isomorphic $O$- or $Sp$-pairs, respectively, that are stable as $GL$-pairs, and the rank of its residue datum is at least the sum of those of the summands.
\end{proposition}
\begin{proof}
Let $(E,\phi)$ be the pair. The form gives a map of Higgs pairs $(F,\phi)\to(F^\vee,-\phi^\vee)$ for every invariant subbundle $F$. If $E$ were not semistable as a $GL(k)$-pair, this map would vanish for its maximal destabilizing invariant subbundle $F$, of positive slope, as $F^\vee$ is semistable of negative slope. Then $F$ would be isotropic, contradicting stability. If $E$ is not stable as a $GL(k)$-pair, it has an invariant subbundle $0\ne F\subsetneq E$ of degree $0$, as it is semistable. Take one of minimal bundle rank. Then $F$ is stable as a $GL$-pair, since its invariant subbundles are invariant in $E$, of degree at most $0$, and of degree $0$ only for $F$ by minimality. The map $F\to F^\vee$ is zero or an isomorphism, and it is not zero, as $F$ is not isotropic. So $E=F\oplus F^\perp$, the form restricts to both summands, and induction on the bundle rank gives the sum. If two summands $E'$, $E''$, with forms $q'$, $q''$, were isomorphic by some $f$, then $f^*q''=\alpha q'$ with $\alpha\in\C^*$, as a stable pair has only scalar endomorphisms, and the graph of $\beta f$ with $\beta^2=-1/\alpha$ would be an isotropic invariant subbundle of degree $0$.

For the ranks, write $E=E'\oplus E''$ with $E'$ one summand, of ranks $r'$, $r''$ and residues $A'_p$, $A''_p$, and let $Q=\Hom(E',E'')$. The Lie algebra of the group splits into those of the two summands and $Q$, compatibly with the residues $A_p=A'_p\oplus A''_p$, so the rank formula gives
\[
2r-2r'-2r''=(2g-2)\rk Q+\sum_p\dim[A_p,Q_{z_p}] .
\]
Let $\mathbb H^\bullet$ be the hypercohomology of the complex $Q\to Q\otimes K(D)$, $u\mapsto[u,\phi]$. As there are no homomorphisms of pairs between $E'$ and $E''$, $\mathbb H^{-1}$ and $\mathbb H^1$ vanish, and the restriction map $\mathbb H^0\to\bigoplus_pQ_{z_p}/[A_p,Q_{z_p}]$ is onto, as in the proof of Proposition~\ref{prop:nontop}. As $Q$ has degree $0$, Riemann--Roch gives $\dim\mathbb H^0=(2g-2+d)\rk Q$, so the right-hand side is the dimension of the kernel of this map. Hence $r\ge r'+r''$, and induction on the number of summands concludes.
\end{proof}

Every $r_i$ is non-negative. Indeed, for a pair that is stable as a $GL$-pair the rank is half the dimension of its residue locus, as above. A $GL(k_i)$-factor is such a pair, and by Proposition~\ref{prop:factors} the rank of an $O(k_i)$- or $Sp(k_i)$-factor is at least the sum of the ranks of its stable summands, which are such pairs. A factor is \emph{rigid} if $r_i=0$ and \emph{non-rigid} otherwise.

\begin{proposition}\label{prop:SLleaf}
Let $(E,\phi)$ be a polystable $SL(n)$-pair, with leaves $\Sigma$ in $\mathcal M_{SL(n)}$ and $\Sigma_{GL}$ in $\mathcal M_{GL(n)}$, and $J=\operatorname{Pic}^0C$. Then the inclusion $\Sigma\subset\Sigma_{GL}$ induces a Galois cover $\Sigma\to\Sigma_{GL}/T^*J$, possibly ramified, for $T^*J$ acting by twisting, with group a subgroup of $J[n]$.
\end{proposition}
\begin{proof}
The pair $(E,\phi)$ is polystable as a $GL(n)$-pair, being a direct sum of stable pairs of degree~$0$. The multiplication $SL(n)\times GL(1)\to GL(n)$, an isogeny with kernel $\mu_n$, induces the map
\[
\mathcal M_{SL(n)}\times\mathcal M_{GL(1)}\longrightarrow\mathcal M_{GL(n)},\qquad\bigl((F,\psi),(\cL,\theta)\bigr)\longmapsto(F\otimes\cL,\psi+\theta\cdot\mathrm{id}),
\]
the tensorization map. We claim that it is the quotient by the free action
\[
\cL'\cdot\bigl((F,\psi),(\cL,\theta)\bigr)=\bigl((F\otimes\cL',\psi),(\cL\otimes{\cL'}^{-1},\theta)\bigr)
\]
of $J[n]$, and that it is \'etale and Poisson.

On framed pairs the map is a quotient by a finite group. Let $X$ and $\mathcal G$ be the space of framed pairs and the framing group for $GL(n)$, and $X'$ and $\mathcal G'$ those for $SL(n)\times GL(1)$, the products of those for $SL(n)$ and $GL(1)$, so that $X'/\!/\mathcal G'=\mathcal M_{SL(n)}\times\mathcal M_{GL(1)}$. We give $\mathfrak{sl}(n)\oplus\mathfrak{gl}(1)$ the invariant form of $\mathfrak{gl}(n)$. A framed $GL(n)$-pair $(F',\psi')$ lifts to $X'$: take $\theta=\tr\psi'/n$, a line bundle $\cL$ with $\cL^n\cong\det F'$, and $(F,\psi)=(F'\otimes\cL^{-1},\psi'-\theta\cdot\mathrm{id})$. Its lifts form a torsor under the finite group $A$ of $\mu_n$-torsors on $C$ trivialized at $D$. A pair and its lift have the same complex $K^\bullet$, so $X'\to X$ is a local isomorphism of symplectic varieties, and $X=X'/A$.

The claim follows by taking invariants. The kernel $\prod_p\mu_n$ of $\mathcal G'\to\mathcal G$ acts on $X'$ through $A$, and the quotient of $A$ by its image is $J[n]$, the group of $\mu_n$-torsors on $C$. So the $\mathcal G$-invariant functions on $X$ are the $J[n]$-invariant functions on $X'/\!/\mathcal G'$, with $J[n]$ acting as displayed. This action is free, as it translates $\cL$, so the tensorization map is \'etale, and Poisson, as $X'\to X$ is symplectic.

It remains to compare the leaves. The $GL(1)$-pairs with zero residues form $T^*J$, which is connected, hence a leaf of $\mathcal M_{GL(1)}$ (Proposition~\ref{prop:nontop}), so $\Sigma\times T^*J$ is a leaf of the product. The tensorization map sends each leaf onto a leaf, as integral curves of Hamiltonian fields lift along it. Hence it maps $\Sigma\times T^*J$ onto $\Sigma_{GL}$, and the preimage of $\Sigma_{GL}$ is the union of the leaves $(\cL'\cdot\Sigma)\times T^*J$. So $\Sigma_{GL}\cong(\Sigma\times T^*J)/J_\Sigma$, where $J_\Sigma\subset J[n]$ is the stabilizer of $\Sigma$, and, as $T^*J$ translates the second factor, the map $\Sigma\to\Sigma_{GL}/T^*J$ is the quotient by $J_\Sigma$.
\end{proof}

\begin{example}\label{ex:SLexception}
Let $g\ge1$, $G=SL(m+1)$ with $m\ge2$, and $(\cL,\theta)\in T^*J$ with $(\cL^{m+1},\theta)\ne(\O,0)$. Write $\cL^{-m}$ for $(\cL^\vee)^{\otimes m}$. The $G$-pair
\[
E=\cL^{-m}\oplus \cL\otimes\C^m,\qquad\phi=(-m\theta)\oplus\theta\cdot\mathrm{id},
\]
has zero residues. Its summands $(\cL^{-m},-m\theta)$ and $(\cL,\theta)$ are non-isomorphic, so
\[
H=\{(a,B)\in GL(1)\times GL(m):a\det B=1\},\qquad L=Z_G(H)=\{(a,b\cdot\mathrm{id}):ab^m=1\}.
\]
An $L$-pair consists of $(\cL_1,\theta_1)$ and $(\cL_2,\theta_2)$ with $\cL_1\otimes \cL_2^m\cong\O$ and $\theta_1+m\theta_2=0$, that is, $(\cL_1,\theta_1)=(\cL_2^{-m},-m\theta_2)$. It is of symmetry $H$ exactly when $(\cL_2^{m+1},\theta_2)\ne(\O,0)$, and $\Gamma_0$ is trivial, as the two factors have different multiplicities. So by Proposition~\ref{prop:leafstructure} the leaf through $E$ is
\[
\Sigma_m=T^*J\setminus\{(\cL,0):\cL^{m+1}\cong\O\},
\]
that is, $T^*J$ without $(m+1)^{2g}$ points. As $\chi(T^*J)=0$, $\chi(\Sigma_m)=-(m+1)^{2g}$, so the leaves $\Sigma_m$, all of dimension $2g$, are pairwise non-isomorphic. Twisting by the line bundles of order dividing $m+1$ acts freely on $\Sigma_m$, with quotient $T^*J\setminus\{0\}$ via $(\cL,\theta)\mapsto(\cL^{m+1},(m+1)\theta)$.
\end{example}

\subsection{Proof of the corollary}\label{sec:proofcor}
A leaf is determined, up to finite data, by the residue loci of its non-rigid factors, which are controlled by Theorem~\ref{thm:stable}.

\begin{proof}[Proof of the corollary]
\emph{(a)} Let $(C,D)$ be fixed and $r\ge1$. By Theorem~\ref{thm:stable} the regular leaves of dimension $2r$ occur for finitely many groups and residue classes at the points of $D$, and for each choice they are finitely many by Corollary~\ref{cor:regularfinite}.

\emph{(b)} A leaf of dimension $0$ is a point, so let $\Sigma$ be a leaf of dimension $2r\ge2$, first for $G\ne SL(n)$. By Proposition~\ref{prop:leafstructure}, $\Sigma\cong U/\Gamma_0$, and a point of $U$ is a tuple of stable $G_i$-pairs $(E_i,\phi_i)$, the factors of $(E,\phi)=\bigoplus_i(E_i,\phi_i)\otimes V_i$. Number the factors so that the non-rigid ones are $i=1,\dots,s$.

We bound the non-rigid factors. By~\eqref{eq:leafdim}, $r=\sum_ir_i$, and every $r_i$ is non-negative (\S\ref{sec:factors}), so $s\le r$ and $r_i\le r$. By Theorem~\ref{thm:stable} for the groups $G_i$ a non-rigid factor occurs for finitely many groups $G_i$ and residue classes at the points of $D$, and each residue locus has finitely many components. So each $R_i$ with $i\le s$ belongs to a finite list. The multiplicities $m_i$ and the rigid factors remain unbounded, and the rest of the proof shows that they enter $\Sigma$ only through finite data.

Let $Y$ be the connected component containing $U$ of the space of $L$-pairs with stable factors and residues in the $L$-orbits of the $A_p$. Then $U$ is a connected component of the open subset of $Y$ of the points of symmetry $H$, and $\Sigma\cong U/\Gamma_0$ is determined by the triple of $Y$, the action of $\Gamma_0$ on $Y$, and $U$. Each comes from a finite list.

The rigid factors are the same at all points of $Y$, and $Y$ is a component of $R_1\times\dots\times R_s$ for $GL(n)$, $O(n)$ and $Sp(n)$, and of a finite sign quotient of a union of products of residue loci with determinant isometries for $SO(n)$. Indeed, by Proposition~\ref{prop:factors}, an $O(k_i)$- or $Sp(k_i)$-factor is an orthogonal sum of pairwise non-isomorphic pairs that are stable as $GL$-pairs. The stable summands of a rigid factor, or the factor itself if it is a $GL(k_i)$-factor, have rank $0$, as their ranks are non-negative with sum at most $r_i=0$, so they are isolated points of their residue loci by Proposition~\ref{prop:nontop}. As residue loci have finitely many components, for given residues there are finitely many rigid factors, so they do not vary on $Y$. For $GL(n)$, $O(n)$ and $Sp(n)$ no condition glues the factors into a $G$-pair. For $SO(n)$, the tensor product of $(det E_i)^{m_i}$ over the orthogonal factors must be trivial. Each determinant line is 2-torsion by orthogonality, so this condition selects connected components of $R_1\times\dots\times R_s$.

For $SO(n)$, use the non-rigid residue loci with isometries from the determinant lines of the orthogonal factors to fixed quadratic lines, as in \S~3.1. At each pole an $O(k_i)$-orbit contains at most two $SO(k_i)$-orbits. These choices and the total orientation determine the $L$-orbit once the rigid residues are fixed. Thus the prescribed $L$-orbits select products from a finite list for each of the at most two orientations. Forgetting the isometries takes the quotient by their sign changes and by the determinant signs of the rigid automorphisms. These actions on the products and the orientation give finitely many quotients.

The group $\Gamma_0$ acts on $Y$ by permuting and dualizing the at most $r$ non-rigid factors and, for $SO(n)$, possibly reversing the orientation: by one of finitely many actions.

The space $Y$ has a finite stratification by patterns. There are finitely many groups and nilpotent residue classes of bundle rank at most $\max_{i\le s}k_i$, so the pairs of rank $0$ and bundle rank at most $\max_{i\le s}k_i$ that are stable as $GL$-pairs form a finite set $\mathcal P$, as above. The \emph{pattern} of a point $y$ of $Y$ records how its non-rigid factors split into stable summands, which of these summands are isomorphic to each other or to an element of $\mathcal P$, which are, for $O(n)$, $SO(n)$ and $Sp(n)$, dual to each other or to an element of $\mathcal P$, and which are self-dual, with a symmetric or an alternating form. A summand of a rigid factor that is isomorphic or dual to a summand of a non-rigid factor has bundle rank at most $\max_{i\le s}k_i$, so it lies in $\mathcal P$. There are finitely many patterns, none of which involves the $m_i$, and $Y$ is the disjoint union of the strata on which the pattern is constant.

The locus $U$ is a connected component of a union of strata. Indeed, let $\tilde G$ be $O(n)$ for $G=SO(n)$ and $G$ otherwise, and let $\Aut_y\subset\tilde G$ be the automorphism group of the pair of $y$ as a $\tilde G$-pair. It contains $H=Z_G(L)$, so $y$ is of symmetry $H$ exactly when $\Aut_y\cap G$ has the dimension and the number of components of $H$. By Schur's lemma, $\Aut_y$ with its determinant is determined, up to isomorphism, by the pattern of $y$, the $m_i$ and the rigid factors, which do not vary on $Y$. So whether $y$ is of symmetry $H$ is constant on each stratum. The strata depend only on $Y$ and on the subset of $\mathcal P$ formed by the summands of the rigid factors. So for fixed $Y$ the locus $U$ is one of finitely many subsets, the triples are finite in number, and so are the leaves.

Finally, let $G=SL(n)$. By Proposition~\ref{prop:SLleaf}, $\Sigma$ is a cover, with a finite abelian group, of $\Sigma_{GL}/T^*J$, and $\Sigma\cong\Sigma_{GL}$ in genus $0$, where $J$ is a point. By~\eqref{eq:leafdim}, $\Sigma_{GL}$ is a leaf of dimension $2r+2g$ for $GL(n)$, so by the above it is $U/\Gamma_0$ for a triple from a finite list. In genus $g\ge1$ its factors are non-rigid, as $2r_i\ge(2g-2)\dim GL(k_i)+2\ge2g$, so $T^*J$ acts on $Y$ by twisting all factors, and it preserves $U$. Hence $\Sigma_{GL}/T^*J$ is one of finitely many varieties, which proves (b).
\end{proof}

\section{The excess of a partition}\label{sec:excess}

The rank of a residue datum is governed by the excesses of its partitions (Proposition~\ref{prop:rank_identity}), so the bounds of Sections~\ref{sec:proofB} and~\ref{sec:rankzero} come from lower bounds on the excess. We find them from the part values and from the nearest rectangle.

Set $\epsilon = 0$ for type $A$, $\epsilon=1$ for type $C$ and $\epsilon = -1$ for types $B$ and $D$. The dimension of the nilpotent orbit of Jordan type $\lambda$ is \cite[Cor.~6.1.4]{collingwood1993nilpotent}
\[
    2^{|\epsilon|} \dim \lambda =  (n+\epsilon) (n - l) + \Delta(\lambda), \qquad \Delta(\lambda) = \sum_{i<j}(\lambda_i-\lambda_j) + \epsilon \leven (\lambda),
\]
where $\Delta(\lambda)$ is the \emph{excess} of $\lambda$ and $\leven$ is the number of even parts of $\lambda$.

The type $A$ excess is $\Delta^0(\lambda):=\sum_{i<j} (\lambda_i - \lambda_j)=\sum_j\lambda^\vee_j(l-\lambda^\vee_j)$. It is non-negative, and it is zero on rectangular partitions $[c^l]$. If the partition is non-rectangular, there is a column $\lambda^\vee_j < l$ and 
\begin{equation} \label{eq:V_defect}
    \Delta^0 \ge \lambda^\vee_j(l-\lambda^\vee_j) \ge l-1.
\end{equation}

\subsection{Excess as a sum over part values}
Let $\lambda$ be a partition with $l$ parts. For an integer $a\ge1$ let $m_a$ be the multiplicity of the part $a$ in $\lambda$, let $l^-_a$ and $l^+_a$ be the numbers of parts smaller and larger than $a$, and put
\begin{equation}\label{eq:localexcess}
\delta_a(\lambda)=m_a(l-1-m_a)+2\,l^-_al^+_a .
\end{equation}
So $\delta_a=-l$ if $\lambda=[a^l]$, and $\delta_a\ge0$ otherwise. If $a$ is not a part, $\delta_a=2\,l^-_al^+_a$ is zero, or $a$ lies between two parts and $\delta_a\ge2(l-1)$.

\begin{proposition}\label{prop:excesssum}
In types $B$ and $D$, $\Delta(\lambda)=\sum_{a\ \mathrm{even}}\delta_a(\lambda)$. In type $C$, $\Delta(\lambda)=l+\sum_{a\ \mathrm{odd}}\delta_a(\lambda)$.
\end{proposition}
\begin{proof}
Let $x_j=\lambda^\vee_j$. The part $j$ has multiplicity $x_j-x_{j+1}$, so $\leven=\sum_{j\ge2}(-1)^jx_j$ and
\begin{equation}\label{eq:columnpairs}
\Delta(\lambda)=\sum_{j\ge2}x_j\bigl(l-x_j+\epsilon(-1)^j\bigr).
\end{equation}
As $x_a=m_a+l^+_a=l-l^-_a$ and $x_{a+1}=l^+_a$,
\[
x_a(l-1-x_a)+x_{a+1}(l+1-x_{a+1})=(m_a+l^+_a)(l^-_a-1)+l^+_a(m_a+l^-_a+1)=m_a(l^-_a+l^+_a-1)+2\,l^-_al^+_a=\delta_a(\lambda).
\]
For $\epsilon=-1$ the left-hand side is the sum of the terms $j=a,a+1$ of~\eqref{eq:columnpairs}, $a$ even. For $\epsilon=1$ it is the sum of the terms $j=a,a+1$, $a$ odd, and the term $j=1$, which is not in~\eqref{eq:columnpairs}, equals $-l$.
\end{proof}

\subsection{Partitions of small excess}
\begin{proposition}\label{cor:smallexcess}
Let $\lambda$ be a $G$-partition with $l$ parts, and let $a$ be even and $b$ odd. Then $\Delta(\lambda)\ge l-1$ in types $B$ and $C$, and $\Delta(\lambda)\ge\max(2l-2,\,l+2)$ in type $D$, unless $\lambda$ is in the table.
\begin{center}\small
\begin{tabular}{@{}clll@{}}
\toprule
row & $\lambda$ & $\Delta(\lambda)$ & types\\
\midrule
1 & $[a^l]$ & $-l$ & $D$\\
2 & $[b^l]$ & $0$ & $B$, $C$, $D$\\
3 & $[a+1,a^{l-1}]$,\quad $[a^{l-1},a-1]$ & $0$ & $B$\\
4 & $[a^{l-2},(a-1)^2]$,\quad $[(a+1)^2,a^{l-2}]$ & $l-2$ & $D$\\
5 & $[a+1,a^{l-2},a-1]$ & $l$ & $D$\\
6 & $[(a+2)^2,a^2]$ & $4=l$ & $D$\\
7 & $[b^{l-2},(b-1)^2]$,\quad $[(b+1)^2,b^{l-2}]$,\quad $l\ge6$ & $2l-6$ & $D$\\
8 & $[a^4,(a-1)^4]$,\quad $[b^4,(b-1)^4]$ & $12=2l-4$ & $D$\\
\bottomrule
\end{tabular}
\end{center}
\end{proposition}
\begin{proof}
In the sums of Proposition~\ref{prop:excesssum} every $m_a$ is even, as $\lambda$ is a $G$-partition. The table lists the partitions for which the sum is below the bound, as follows.

\emph{Type $C$.} For $\lambda=[b^l]$, $\Delta=l+\delta_b=0$. Otherwise no term is negative, and $\Delta\ge l$.

\emph{Type $B$.} Here $l$ is odd. A term with $2\le m_a\le l-3$ is at least $2(l-3)\ge l-1$, and so is a non-zero term with $m_a=0$. So $\Delta<l-1$ only if all terms vanish: every even number is a part of multiplicity $l-1$, or is not a part and not between two parts. Then $\lambda$ is $[b^l]$, $[a+1,a^{l-1}]$ or $[a^{l-1},a-1]$.

\emph{Type $D$.} Here $l$ is even, and $[a^l]$ has $\Delta=\delta_a=-l$. For any other $\lambda$ the terms are even and non-negative, and a non-zero term is at least $l-2$. Moreover, for $l=2$ one has $2l^-_al^+_a=2$, hence $\delta_a \ge \max(l-2,2)$. The non-zero terms smaller than $\max(2l-2,l+2)$ are
\begin{center}\small
\begin{tabular}{@{}lllll@{}}
\toprule
$\delta_a$ & $l-2$ & $l$ & $2l-6$ & $12$\\
\midrule
$m_a$ & $l-2$ & $l-2$ & $2$,\quad $l\ge6$ & $4$,\quad $l=8$\\
$l^-_al^+_a$ & $0$ & $1$ & $0$ & $0$\\
\bottomrule
\end{tabular}
\end{center}
since $m(l-1-m)$ is concave in $m$, and $l^-_al^+_a$ is zero or at least $l-m_a-1$, in which case $\delta_a \ge (m_a+2)(l-1-m_a)$. If no term is non-zero, $\lambda=[b^l]$. If $\delta_a$ is the only non-zero term, the parts of $\lambda$ lie in $\{a-1,a,a+1\}$ and $\lambda=[(a+1)^{l^+_a},a^{m_a},(a-1)^{l^-_a}]$, and the four columns give rows 4, 5, 7, 8. If two or more terms are non-zero, then $\Delta\ge\max(2l-2,l+2)$, unless exactly two terms are non-zero and equal to $l-2$. Then two even numbers have multiplicity $l-2$, so $l=4$, no even number lies between the parts, and $\lambda=[(a+2)^2,a^2]$.
\end{proof}

\subsection{Excess near a rectangle}
\begin{figure}[h]
\centering
\begin{tikzpicture}[scale=0.42]
  \fill[gray!20] (0,0) rectangle (2,-3) (0,-3) rectangle (1,-4);
  \fill[gray!55] (2,0) rectangle (5,-1) (2,-1) rectangle (4,-2);
  \draw (0,0) grid (5,-1) (0,-1) grid (4,-2) (0,-2) grid (2,-3) (0,-3) grid (1,-4);
  \draw[very thick] (0,0) rectangle (2,-4);
  \foreach \z [count=\j] in {0,1,2,2,1} \node[font=\scriptsize] at (\j-0.5,-4.6) {$\z$};
  \node[font=\scriptsize,anchor=east] at (-0.2,-4.6) {$z_j$};
\end{tikzpicture}
\caption{The partition $\lambda=[5,4,2,1]$, $l=4$, $a=2$: the nearest rectangle $[2^4]$ (thick), the removed box (white) and the added boxes (dark), with $T=6$, $\rho=4$.}\label{fig:nearrect}
\end{figure}
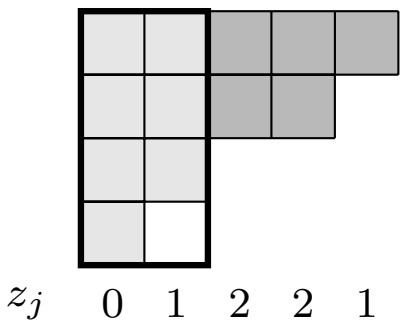

Let $\lambda$ be a partition with $l$ parts and column heights $x_j=\lambda^\vee_j$. Call a column \emph{long} if $x_j>l/2$, and let $a$ be the number of long columns. The diagram of $\lambda$ and the rectangle $[a^l]$, its \emph{nearest rectangle}, differ by $z_j$ boxes in column $j$, where $z_j=l-x_j$ for a long column and $z_j=x_j$ otherwise (Figure~\ref{fig:nearrect}). 

Put
\[
T=\sum_jz_j,\qquad \rho=n-al,\qquad \beta=T-\eta ,
\]
where $\eta=1$ if $a$ is even and $\eta=0$ if $a$ is odd.
Then $|\rho|\le T$ and $\rho\equiv T\pmod 2$. The long columns are those with $j\le a$. Every column has $x_j(l-x_j)=z_j(l-z_j)\ge\frac12lz_j$, so
\begin{equation}\label{eq:nearrect0}
\Delta^0(\lambda)\ge\tfrac12\,lT .
\end{equation}
Put
\[
\theta=\sum_{j\le a}z_j\bigl(z_j-(-1)^j\bigr)+\sum_{j>a}z_j\bigl(z_j+(-1)^j\bigr).
\]

\begin{proposition}\label{lem:nearrect}
    In types $B$ and $D$, $\Delta(\lambda)=l\beta-\theta$ and $0\le\theta\le T^2+T$.
\end{proposition}
\begin{proof}
By~\eqref{eq:columnpairs}, $\Delta=\sum_{j\ge2}b_j$ with $b_j=x_j\bigl(l-x_j-(-1)^j\bigr)$. A long column has $x_j=l-z_j$ and
\[
b_j=(l-z_j)\bigl(z_j-(-1)^j\bigr)=lz_j-(-1)^jl-z_j\bigl(z_j-(-1)^j\bigr),
\]
another column has $x_j=z_j$ and $b_j=lz_j-z_j\bigl(z_j+(-1)^j\bigr)$. As $z_1=0$ and $\sum_{j=2}^a(-1)^j=\eta$, the sum is $l(T-\eta)-\theta=l\beta-\theta$. Every term of $\theta$ lies between $z_j(z_j-1)\ge0$ and $z_j(z_j+1)$, and $\sum_jz_j(z_j+1)\le T^2+T$.
\end{proof}

\section{The rank and the orbifold of a datum}\label{sec:orbifold}
We write the rank of a residue datum through the excesses of its partitions (Proposition~\ref{prop:rank_identity}). On the wall $d_n=0$ the rank is governed by $-n\chi$, where $\chi$ is the Euler characteristic of an orbifold attached to the datum (Proposition~\ref{lem:euler}). We also recall which orbifold signatures are spherical, Euclidean and hyperbolic (Proposition~\ref{prop:orbi}).

\subsection{The rank identity}
\begin{proposition}\label{prop:rank_identity}
    A residue datum $\lambda^\bullet$ of genus $0$ and rank $r$ satisfies
    \begin{equation}\label{eq:rank_identity}
        \begin{split}
            4r = (n+\epsilon)d_n + \sum_p \Delta_p &\qquad \text{types $B$, $C$, $D$,}\\
            2r-2 = nd_n + \sum_p \Delta^0_p &\qquad \text{type $A$.}
        \end{split}
    \end{equation}
\end{proposition}
\begin{proof}
    \emph{Type $A$.} At each puncture $n^2 - \sum_j (\lambda_j^\vee)^2 = n(n-l) + \Delta^0$, so in total 
    \[
     2r-2 = \sum_p (n^2 - \sum_j (\lambda_j^\vee)^2) - 2n^2 = n d_n + \sum_p \Delta^0_p.
    \]
    \emph{Types $B$, $C$, $D$.} Here $\dim G = \frac{1}{2}(n^2+\epsilon n)$, and the sum over the punctures is
    \[
        4r = \sum_p ((n+\epsilon) (n - l_p)  + \Delta_p) - 2n(n + \epsilon) = (n+\epsilon)d_n + \sum_p \Delta_p.
    \]
\end{proof}

\begin{proposition}\label{cor:reduction}
    Removing a part $1$ from every partition is a bijection from the effective $SO(n)$ residue data of rank $r$ with $d_n=-2$ to the $SO(n-1)$ residue data of rank $r$ with $d_{n-1}=0$.
\end{proposition}
\begin{proof}
Let $\lambda'^p$ be $\lambda^p$ with one part $1$ removed: a $G$-partition of $n-1$ with $l_p-1$ parts, not equal to $[1^{n-1}]$. Then
\[
d_{n-1}=(n-1)(d-2)-\sum_p(l_p-1)=d_n+2=0 .
\]
Removing the smallest part $1$ lowers $\sum_{i<j}(\lambda_i-\lambda_j)$ by $\sum_i(\lambda_i-1)=n-l_p$ and does not change $\leven$, so $\Delta(\lambda'^p)=\Delta_p-(n-l_p)$. As $\sum_p(n-l_p)=2n+d_n=2n-2$, the rank identity~\eqref{eq:rank_identity} gives
\[
4r'=\sum_p\Delta(\lambda'^p)=\sum_p\Delta_p-2n+2=(n-1)d_n+\sum_p\Delta_p=4r .
\]
Adding a part $1$ to every partition is the inverse map: its image has $d_n=-2$ and a part $1$ in every partition, so it is effective.
\end{proof} 

\subsection{Elliptic and parabolic punctures, signatures}
Call a puncture \emph{elliptic} if $\Delta_p \le 0$ and \emph{parabolic} otherwise. By~\eqref{eq:V_defect} in type $A$ and by Proposition~\ref{cor:smallexcess} in types $B$, $C$, $D$, an elliptic puncture is a rectangle $[w_p^{l_p}]$ up to one box, that is, $n = w_pl_p + \rho_p$ with $\rho_p \in \{0,\pm 1\}$, except an even rectangle in type $D$, which we write as $[(2w_p)^{l_p}]$, with $\rho_p=0$. We call $w_p$ the \emph{order} of an elliptic puncture, and a parabolic puncture has order $\infty$. The tuple of orders forms the \emph{signature} of $\lambda^\bullet$ with associated orbifold Euler characteristic
\[
    \chi = 2 - k - \sum_{\mathrm{ell}} \left( 1- \frac{1}{w_p} \right),
\]
where $k$ is the number of parabolic punctures. The names follow the $2$-orbifolds \cite[Thm.~13.3.6]{thurston1980geometry}: for $k=0$ these are spheres with cone points of orders $w_p$, and a parabolic puncture is a cusp. Notice that order-one punctures $[2^{n/2}]$ (type $D$) contribute $0$ to $\chi$ and that is why we omit them in the signature. If $\chi$ is positive, zero or negative we say that the signature (and the orbifold) is spherical, Euclidean or hyperbolic respectively. We write $e$ for the number of elliptic punctures and $w_1,\dots,w_e$ for their orders.
 
\begin{proposition}\label{prop:orbi}
    The spherical and Euclidean signatures with $k$ parabolic punctures are those in the table. A hyperbolic signature with $k$ parabolic punctures has $-\chi$ at least the value in the last column, attained by the signature given there.
    \begin{center}\small
\begin{tabular}{@{}clll@{}}
\toprule
$k$ & spherical, $\chi>0$ & Euclidean, $\chi=0$ & hyperbolic: least $-\chi$\\
\midrule
$0$ & $()$, $(w)$, $(w,w')$, $(2,2,w)$, & $(2,2,2,2)$, $(3,3,3)$, & $\frac1{42}$, $(2,3,7)$\\
 & $(2,3,3)$, $(2,3,4)$, $(2,3,5)$ & $(2,4,4)$, $(2,3,6)$ & \\
$1$ & $(\infty)$, $(w,\infty)$ & $(2,2,\infty)$ & $\frac16$, $(2,3,\infty)$\\
$2$ & -- & $(\infty,\infty)$ & $\frac12$, $(2,\infty,\infty)$\\
$\ge3$ & -- & -- & $k-2$, $(\infty^k)$\\
\bottomrule
\end{tabular}
\end{center}
\end{proposition}
\begin{proof}
    Every elliptic term $1-1/w_i$ lies in $[\frac12,1)$. If $k\ge3$, then $-\chi=k-2+\sum_i(1-1/w_i)\ge k-2$, with equality only for $e=0$. If $k=2$, then $-\chi=\sum_i(1-1/w_i)$, which is $0$ for $e=0$ and at least $\frac12$ otherwise, with equality only for $(2)$. If $k=1$, then $\chi=1-\sum_i(1-1/w_i)$: it is $1$ for $e=0$ and $1/w_1$ for $e=1$. For $e=2$ it is $1/w_1+1/w_2-1$, which is $0$ for $(2,2)$, $-\frac16$ for $(2,3)$ and at most $-\frac14$ otherwise. For $e\ge3$ it is at most $-\frac12$. If $k=0$, then $\sum_i(1-1/w_i)\le2$ forces $e\le4$, and $e=4$ only for $(2,2,2,2)$, where $\chi=0$. For $e\le2$, $\chi=\sum_i1/w_i+2-e>0$. For $e=3$, $\chi=\sum_i1/w_i-1$, and $\sum_i1/w_i\ge1$ forces $w_1\le3$: $w_1=3$ gives only $(3,3,3)$, and $w_1=2$ needs $1/w_2+1/w_3\ge\frac12$, that is, $(2,2,w)$, $(2,3,w_3)$ with $w_3\le6$, or $(2,4,4)$, and equality holds exactly for $(3,3,3)$, $(2,3,6)$, $(2,4,4)$. Among the hyperbolic signatures with $k=0$, $e\ge5$ gives $-\chi\ge\frac12$, $e=4$ gives $-\chi\ge\frac16$, attained by $(2,2,2,3)$, and for $e=3$, $-\chi=1-\sum_i1/w_i$ is least for $(2,3,7)$, with value $\frac1{42}$: $(2,3,w_3)$ needs $w_3\ge7$, $(2,4,w_3)$ needs $w_3\ge5$ and gives at least $\frac1{20}$, $(2,w_2,w_3)$ with $w_2\ge5$ gives at least $\frac1{10}$, and $w_1\ge3$ gives at least $\frac1{12}$, attained by $(3,3,4)$.
\end{proof}

\begin{proposition}\label{lem:euler}
    If $d_n=0$, then  
    \[
         4r = -n\chi + \sum_{\mathrm{par}} (\Delta_p-l_p) + \sum_{\mathrm{ell}} \frac{\rho_p}{w_p}
    \]
    with $2r-2$ in place of $4r$ in type $A$.
\end{proposition}
\begin{proof}
    For an elliptic puncture $l_p = (n-\rho_p)/w_p+\Delta_p$: here $\Delta_p=0$, except for an even rectangle in type $D$, where $l_p=n/(2w_p)$ and $\Delta_p=-l_p$. Hence the condition $d_n=0$ reads as 
    \[
        n\left(d-2 - \sum_{\mathrm{ell}} \frac{1}{w_p}\right) = \sum_{\mathrm{par}} l_p - \sum_{\mathrm{ell}} \frac{\rho_p}{w_p} + \sum_{\mathrm{ell}} \Delta_p,
    \]
    and the left-hand side is $-n\chi$. Add $\sum_{\mathrm{par}}\Delta_p$ to both sides of the equation and use the rank identity together with $d_n=0$. 
\end{proof}

\section{Effective residue data of positive rank: proof of \texorpdfstring{Theorem~\ref{thm:main}}{Theorem B}}\label{sec:proofB}
We bound $n$ and $d$ for effective residue data of positive rank, type by type, which proves Theorem~\ref{thm:main}. Large $n$ forces the wall condition, and then Proposition~\ref{lem:euler} bounds $-n\chi$ by the rank.

\begin{proof}[Proof of Theorem~\ref{thm:main}]
We use Propositions~\ref{thm:typeA}, \ref{thm:typeBC} and~\ref{thm:typeD}, proved below. Let $\lambda^\bullet$ be an effective residue datum of rank $r\ge1$. If $d_n\ge0$, Proposition~\ref{thm:typeA} gives (a) or, as an effective affine rectangular datum has $n=\max_pM_p$, (b), Proposition~\ref{thm:typeBC} gives (c), and Proposition~\ref{thm:typeD} gives (d). Otherwise the type is $B$ or $D$, $d_n=-2$ and every partition has a part $1$, and Proposition~\ref{cor:reduction} gives (e). In (e) the datum for $SO(n-1)$ has $d_{n-1}=0$ and the same rank and number of punctures, so it satisfies the bounds of (c) or (d). In every case $n$ and $d$ are bounded in terms of $r$, which leaves finitely many data.
\end{proof}

\subsection{Type \texorpdfstring{$A$}{A}}
\begin{proposition}\label{thm:typeA}
    Let $\lambda^\bullet$ be a type $A$ residue datum of rank $r$ with $d_n\ge0$. Then the datum satisfies one of the following:
    \begin{enumerate}[label=(\alph*),nosep]
        \item $r\ge1$, $n\le12r-6$ and $d\le2n+2r-2$;
        \item $r=1$ and $\lambda^\bullet$ is affine rectangular.
    \end{enumerate}
\end{proposition}
\begin{proof}
    The rank identity
    \[
        2r-2 = nd_n + \sum_p \Delta^0_p
    \]
    has only non-negative terms on the right-hand side, hence
    \[
        r \ge 1, \qquad nd_n \le 2r-2.
    \] 
    To bound $d$, we use $2n+d_n = \sum_p (n-l_p) \ge d$ and $n d_n \le 2r-2$ to get $d \le 2n+2r-2$.

    Suppose $n\ge 12r-5$ for the rest of the proof. In particular, $n > 2r-2$, hence $d_n=0$. If the number $k$ of parabolic punctures is zero, every puncture is rectangular, so $2r-2 = \sum_p \Delta^0_p = 0$ and $\chi = 0$. Then $\lambda^\bullet$ is affine rectangular and $r=1$. If $k\ge 1$, then $\chi \ge 0$ only for the signature $(2,2,\infty)$ (other signatures have $d<3$), where the wall condition $n=\sum_p l_p = \frac{n}{2} + \frac{n}{2} + l_3$ gives $l_3=0$, a contradiction. Since $l_p \le \Delta^0_p + 1$ for parabolic punctures, Proposition~\ref{lem:euler}  yields $-n \chi \le 2r-2+k$. For $k=1,2,\ge 3$ the bound is $n \le 6(2r-1)$, $n\le 4r$ and $n \le (2r-2+k)/(k-2) \le 2r+1$, which contradicts the original assumption.
\end{proof}
\begin{remark}\label{rem:oshima}
    This proposition is a weaker form of a theorem of Oshima. Put $m_{p,\nu}=\lambda^\vee_{p,\nu}$. Then $d_{\max}(m)=-d_n\le0$ and $\operatorname{idx}m=(\gamma,\gamma)=2-2r$, so $m$ is realizable, and irreducibly realizable unless $\lambda^\bullet$ is affine rectangular with $n>\max_pM_p$. Hence $m$ is a fundamental tuple~\cite[Thm.~6.14(i),(iii), Def.~6.15]{Oshima2012}, and \cite[Prop.~7.13]{Oshima2012} gives $n\le3(2r-2)+6=6r$ and $d\le r+3$. The short proof above is the model for types $B$ and $C$.
\end{remark}
\subsection{Types \texorpdfstring{$B$}{B} and \texorpdfstring{$C$}{C}}

\begin{proposition}\label{thm:typeBC}
    Let $\lambda^\bullet$ be a residue datum of type $B$ or $C$ of rank $r\ge1$ with $d_n\ge0$. Then $n\le24r+9$ and $d\le2n+4r$.
\end{proposition}
\begin{proof}
    The rank identity
    \[
        4r = (n+\epsilon)d_n + \sum_p \Delta_p
    \]
    has only non-negative terms on the right-hand side, hence $(n+\epsilon)d_n \le 4r$. It allows us to bound $d$ right away: $\sum_p (n-l_p) = 2n+d_n$ with $n-l_p \ge 1$ and $d_n \le 4r$, hence $d \le 2n+4r$.

    Suppose $n\ge 24r+10$ for the rest of the proof. In particular, $n+\epsilon > 4r$, hence $d_n=0$. We thus have
    \[
    \sum_p l_p = (d-2)n, \qquad \sum_p \Delta_p = 4r.
    \]
    Elliptic punctures have $\Delta_p=0$, hence $\sum_p \Delta_p = 4r>0$ implies that at least one puncture is parabolic. Write $\alpha = \sum_{\mathrm{ell}} |\rho_p|/w_p$. With $k\ge 1$, $\chi\ge 0$ leaves only the signature $(2,2,\infty)$, for which the wall condition reads 
    \[
    n=\sum_p l_p= \frac{n-\rho_1}{2} + \frac{n-\rho_2}{2} + l_3. 
    \]
    Thus, $0<l_3 = (\rho_1+\rho_2)/2 \le 1$, which is absurd in type $C$, where $\rho_p=0$. In type $B$ we get $l_3=1$, that is, $\lambda^3 = [n]$, a rectangle, so $\lambda^3$ is elliptic, contradicting $k=1$. Therefore, $\chi<0$  and Proposition~\ref{lem:euler} together with $l_p-1 \le \Delta_p$ and $|\rho_p|\le 1$ (by Proposition~\ref{cor:smallexcess}) gives 
    \[
        -n\chi \le 4r + k + \alpha \le 4r + k + \sum_{\mathrm{ell},\ w_p\text{ even}}\frac{1}{w_p}.
    \]
    
    Here $d=e+k\ge 3$ and $k\ge1$. Assume $(k,e)\neq(1,2)$, that is $k\ge2$ or $e\ge 3$. Since the order of elliptic puncture is at least two, $-\chi = k-2+ \sum_{\mathrm{ell}} (1-1/w_p) \ge k-2+e/2 \ge 1/2$. Together with $\alpha \le e/2$ it yields 
    \[
        n \le \frac{4r+k+e/2}{k-2+e/2} = 1+ \frac{4r+2}{k-2+e/2} \le 8r + 5,
    \] 
    which contradicts the original hypothesis. 

    The last remaining case is $k=1$ and $d=3$, which has the signature $(w_1,w_2, \infty)$, $-\chi = 1 - 1/w_1 - 1/w_2>0$. If $(w_1,w_2) = (2,3)$, then $\chi = -1/6$, $\alpha \le 1/2$ so $n \le 6(4r+1+1/2) = 24r+9$. If $(w_1,w_2) = (2,\ge 4)$, then $-\chi \ge 1/4$, $\alpha \le 1/2 + 1/4$ and $n \le 4(4r+1+3/4) = 16r+7$. If $w_1,w_2 \ge 3$, then $-\chi \ge 1/3$, $\alpha \le 1/4 + 1/4$, so $n \le 3(4r+1+1/2)$, that is $n\le 12r+4$. All of these bounds contradict the original assumption on $n$.
\end{proof}

\subsection{Type \texorpdfstring{$D$}{D}}
Type $D$ differs from types $B$ and $C$ in two ways: even rectangles have negative excess, and spherical signatures occur. The spherical case is treated through the nearest rectangle (Proposition~\ref{lem:nearrect}).

\begin{proposition}\label{thm:typeD}
    Let $\lambda^\bullet$ be a type $D$ residue datum of rank $r\ge1$ with $d_n \ge 0$. Then $n \le 40r + 720$ and $d \le n+r+2$.
\end{proposition}
\begin{proof}
\noindent The bound on $d$ is proved first, for all $n$. The bound on $n$ is proved case by case:
\begin{center}\small
\begin{tabular}{@{}lll@{}}
\toprule
case & bound & proved in\\
\midrule
$d_n\ge3$ & $n\le4r+6$ & reduction to $d_n=0$\\
$d_n=2$ & $n\le24r+32$ & reduction to $d_n=0$\\
$d_n=0$, $\chi<0$ & $n\le24r+24$ & Euler characteristic trichotomy\\
$d_n=0$, $\chi=0$ & $n\le16r+36$ & Euclidean case\\
$d_n=0$, $\chi>0$ & $n\le40r+720$ & spherical case\\
\bottomrule
\end{tabular}
\end{center}

\smallskip\noindent\emph{Reduction to $d_n=0$.}
By Proposition~\ref{cor:smallexcess}, an even rectangle has $-\Delta_p=l_p\le n-l_p$ and any other partition has $\Delta_p\ge0$. As $\sum_p(n-l_p)=2n+d_n$, the rank identity~\eqref{eq:rank_identity} gives
\[
    (n-1)d_n=4r-\sum_p\Delta_p\le4r+2n+d_n,\qquad\text{that is,}\qquad d_n\le2+\frac{4r+4}{n-2}.
\]

\smallskip\noindent Each $n-l_p$ is even and positive, so $2d\le\sum_p(n-l_p)=2n+d_n$. As $n\ge4$, the display gives $d_n\le2r+4$, hence $d\le n+r+2$. This is the bound on $d$.

\smallskip\noindent From now on $n>4r+6$. Then the display gives $d_n<3$. Type $D$ partitions have even $l_p$, so $d_n$ is even, and $d_n\in\{0,2\}$.

\smallskip\noindent If $d_n=2$, adding a part $1$ to each partition turns the datum into a type $B$ datum with $n'=n+1$ and
\[
    d'_{n+1}=d_n-2=0,\qquad 4r'=n(d_n-2)+\sum_p\bigl(\Delta_p+n-l_p\bigr)=4r+2d_n=4r+4.
\]
Proposition~\ref{thm:typeBC} applies: $n+1\le24(r+1)+9$.

\smallskip\noindent From now on $d_n=0$. The rank identity reads $4r=\sum_p\Delta_p>0$, so at least one puncture is parabolic: $k\ge1$. Let $m$ be the number of punctures $[2^{n/2}]$. They have order one and are omitted from the signature.

\smallskip\noindent\emph{The Euler characteristic trichotomy.}
By Proposition~\ref{cor:smallexcess}, elliptic punctures in type $D$ are rectangles, so $\rho_p=0$ and Proposition~\ref{lem:euler} reads
\[
    4r=-n\chi+\sum_{\mathrm{par}}(\Delta_p-l_p).
\]
By the table of Proposition~\ref{cor:smallexcess}, a parabolic puncture is of one of two kinds:
\begin{itemize}[nosep]
\item $\lambda^p$ is in row 4 or 5, two boxes away from an even rectangle $[a^{l_p}]$. Then $\Delta_p-l_p$ is $-2$ or $0$, and $n=al_p+\rho_p$ with $\rho_p\in\{0,\pm2\}$.
\item Otherwise $\Delta_p-l_p\ge l_p-6$.
\end{itemize}
In both cases $\Delta_p-l_p\ge-2$: in the second case this is clear for $l_p\ge4$, and for $l_p=2$ the partition is not in the table, so $\Delta_p\ge l_p+2$.

\smallskip\noindent There are three cases.
\begin{itemize}[nosep]
\item $\chi<0$ and $k\ge3$. Then $-\chi\ge k-2$, so $n(k-2)\le4r+2k$ and $n\le2+(4r+4)/(k-2)\le4r+6$, which is excluded.
\item $\chi<0$ and $k\le2$. Then $-\chi\ge\frac16$ by Proposition~\ref{prop:orbi}, so $n\le6(4r+2k)\le24r+24$.
\item $\chi\ge0$. By Proposition~\ref{prop:orbi} the signature is $(2,2,\infty)$ or $(\infty,\infty)$, with $\chi=0$, or $(\infty)$ or $(w,\infty)$, with $\chi>0$.
\end{itemize}

\smallskip\noindent\emph{Euclidean case ($\chi=0$).}
Now $0<4r=\sum_{\mathrm{par}}(\Delta_p-l_p)$, so some parabolic puncture $q$ has a positive term, and then $\Delta_q-l_q\ge l_q-6$. There is at most one other parabolic puncture, and its term is at least $-2$. Hence
\[
    l_q\le4r+8.
\]
\begin{itemize}[nosep]
\item $(2,2,\infty)$. The elliptic punctures are $[4^{n/4}]$, and the wall condition gives $l_q=(m+1)n/2<n$. So $l_q=n/2$ and $n\le8r+16$.
\item $(\infty,\infty)$. The wall condition is $l_q+l_{q'}=mn/2$, with $m\ge1$.

If $\Delta_{q'}-l_{q'}\ge l_{q'}-6$, then $4r\ge l_q+l_{q'}-12=mn/2-12$ and $n\le8r+24$.

Otherwise $\lambda^{q'}$ is two boxes away from an even rectangle $[a^{l_{q'}}]$, so $l_{q'}=(n-\rho')/a$ with $|\rho'|\le2$, and $l_q=mn/2-(n-\rho')/a$. For $m=1$ and $a=2$ this is $l_q=\rho'/2\le1$, but $l_q$ is even and positive. Otherwise $m\ge2$ or $a\ge4$, so $l_q\ge n/4-1$ and $n\le4(l_q+1)\le16r+36$.
\end{itemize}

\noindent\emph{Spherical case ($\chi>0$).} The signature is $(\infty)$ or $(w,\infty)$. There is one parabolic puncture $q$, and we write $l=l_q$. Let $S$ be the total number of parts of the even rectangles. The rank identity reads $4r=\Delta_q-S$, so by Proposition~\ref{lem:nearrect}
\[
    4r+\theta=\beta l-S,\qquad 0\le\theta\le T^2+T .
\]
We show that $4r+\theta\ge n/10$ and that $\theta\le72$, unless $n\le24r$.

\smallskip\noindent The wall condition determines $l$ and $S$.
\begin{itemize}[nosep]
\item $(\infty)$. The wall condition gives $l=(m-2)n/2<n$, so $m=3$.
\item $(w,\infty)$. The elliptic puncture is $[c^{l_R}]$ with $c\ge3$ and $n=cl_R$. Put $\tau=1$ if $c$ is even and $\tau=0$ if $c$ is odd. The wall condition gives $l=mn/2-l_R<n$, so $m\in\{1,2\}$, and $S=mn/2+\tau l_R$.
\end{itemize}
Hence $\beta l-S=h\cdot\mu$ with an integer $h$:
\begin{center}\small
\begin{tabular}{@{}llllll@{}}
\toprule
signature & $m$ & $l$ & $S$ & $h$ & $\mu$\\
\midrule
$(\infty)$ & $3$ & $\frac n2$ & $\frac{3n}2$ & $\beta-3$ & $\frac n2$\\[1mm]
$(w,\infty)$ & $1$ & $\frac12(c-2)\,l_R$ & $\frac12(c+2\tau)\,l_R$ & $\beta(c-2)-c-2\tau$ & $\frac{l_R}2=\frac n{2c}$\\[1mm]
$(w,\infty)$ & $2$ & $(c-1)\,l_R$ & $(c+\tau)\,l_R$ & $\beta(c-1)-c-\tau$ & $l_R=\frac nc$\\
\bottomrule
\end{tabular}
\end{center}
As $4r+\theta>0$, we have $h\ge1$ in every row.

\smallskip\noindent For the bound $4r+\theta\ge n/10$ we claim that $h\ge1$, $h\ge c/5$ and $h\ge c/4$ in the three rows. Then $4r+\theta=h\mu$ is at least $n/2$, $n/10$ and $n/4$. As $\lambda^q$ is not a rectangle, $T\ge1$, and $T\equiv\rho\pmod2$ is even, as $n$ and $l$ are. So $T\ge2$ and $\beta=T-\eta\ge1$.
\begin{itemize}[nosep]
\item $(\infty)$. Nothing to prove.
\item $(w,\infty)$, $m=1$. If $c\le5$, then $h\ge1\ge c/5$. Let $c\ge6$.

For $\beta=1$, $h=-2-2\tau<0$: impossible.

For $\beta=2$, $h=c-4-2\tau$. This is $c-4\ge c/5$ for $c$ odd, and $c-6$ for $c$ even, where $h\ge1$ needs $c\ge8$, and then $c-6\ge c/5$.

For $\beta\ge3$, $h\ge2c-6-2\tau\ge2c-8\ge c/5$.
\item $(w,\infty)$, $m=2$. If $c\le4$, then $h\ge1\ge c/4$. Let $c\ge5$.

For $\beta=1$, $h=-1-\tau<0$: impossible.

For $\beta\ge2$, $h\ge c-2-\tau\ge c-3\ge c/4$.
\end{itemize}

\smallskip\noindent For the bound on $\theta$, note that in every row $l\ge n/6$ and $S\le3l$: for $m=1$, $l/n=(c-2)/2c\ge\frac16$ and $S/l=(c+2\tau)/(c-2)\le3$, and for $m=2$, $l/n=(c-1)/c\ge\frac23$ and $S/l=(c+\tau)/(c-1)\le\frac53$. By~\eqref{eq:nearrect0}, $\Delta^0_q\ge\frac12lT$, so
\[
    4r=\Delta_q-S\ge\Delta^0_q-l-S\ge l\Bigl(\frac T2-4\Bigr).
\]
\begin{itemize}[nosep]
\item If $T\ge10$, then $4r\ge l\ge n/6$ and $n\le24r$.
\item If $T\le8$, then $\theta\le T^2+T\le72$, and $n\le10(4r+\theta)\le40r+720$.\qedhere
\end{itemize}
\end{proof}

\section{Effective residue data of rank zero: proof of \texorpdfstring{Theorem~\ref{thm:rankzero}}{Theorem C}}\label{sec:rankzero}

We list the effective residue data of rank $0$, which proves Theorem~\ref{thm:rankzero}, and realize family (b) (Proposition~\ref{ex:familyb}). In types $B$ and $C$ every term of the rank identity vanishes, so all punctures are elliptic and the datum is on the wall. In type $D$ the even rectangles have negative excess, and the parabolic punctures that pay for them are found from Proposition~\ref{cor:smallexcess}.

In type $A$, $r\ge1$ by Proposition~\ref{thm:typeA}. By Proposition~\ref{cor:reduction} the data with $d_n=-2$ are those of case (g), and we may assume $d_n\ge0$. The proof has four parts.
\begin{center}\small
\begin{tabular}{@{}lll@{}}
\toprule
& data & cases\\
\midrule
\S\ref{sec:rzBC} & types $B$ and $C$ & cases (a), (b), (c), (e)\\
\S\ref{sec:rzoffwall} & type $D$, $d_n>0$ & $3$ data of case (f)\\
\S\ref{sec:rzeuclid} & type $D$, $d_n=0$, $\chi=0$ & cases (a), (d) and $5$ data of case (f)\\
\S\ref{sec:rzspherical}, \S\ref{sec:rzpartitions} & type $D$, $d_n=0$, $\chi>0$ & $23$ data of case (f)\\
\bottomrule
\end{tabular}
\end{center}
In \S\ref{sec:rzBC} and \S\ref{sec:rzeuclid} the data are sorted by their signature.

\subsection{Types \texorpdfstring{$B$}{B} and \texorpdfstring{$C$}{C}}\label{sec:rzBC}
By Proposition~\ref{cor:smallexcess} every term of the rank identity is non-negative, so $d_n=0$ and every $\Delta_p=0$: all punctures are elliptic, $k=0$, and Proposition~\ref{lem:euler} reads
\begin{equation}\label{eq:rigidBC}
n\chi=\sum_p\frac{\rho_p}{w_p}.
\end{equation}

\smallskip\noindent\emph{Type $C$.} Here $\rho_p=0$ and the orders are odd, so $\chi=0$, and the signature is $(3,3,3)$ by Proposition~\ref{prop:orbi}: case (a).

\smallskip\noindent\emph{Type $B$: the punctures.} By Proposition~\ref{cor:smallexcess} the elliptic punctures are
\begin{itemize}[nosep]
\item $[w^l]$ with $w$ odd, of order $w$ and $\rho=0$;
\item $[w+1,w^{l-1}]$ with $w$ even and $l\ge3$ odd, of order $w$ and $\rho=1$;
\item $[w^{l-1},w-1]$ with $w$ even and $l\ge3$ odd, of order $w$ and $\rho=-1$.
\end{itemize}
We give $[n]$ the order $n$. So $\rho_p=\pm1$ for $w_p$ even and $\rho_p=0$ for $w_p$ odd, and an even order $w$ forces $n\ge3w-1\ge5$, since $w$ has even multiplicity $l-1$ and $l=1$ is the case $[n]$. Some order is even, unless the signature is $(3,3,3)$: if all orders are odd, then $\chi=0$ by~\eqref{eq:rigidBC}, as in type $C$. Also $d\ge3$, as $\sum_p(n-l_p)=2n$ and $n-l_p<n$. For $n=3$ the only partition is $[3]$, so $2d=6$ and $d=3$. If $d\ge5$, then $n\ge5$, and $n-l_p\ge\frac{n-1}2$, which holds for the three kinds of punctures, gives $5(n-1)\le4n$, so $n=5$ and every $l_p=3$: the datum $[2^2,1]^5$, of case (e).

\smallskip\noindent\emph{Type $B$: the solutions.} Let $d\le4$. The tables give, for each signature, the equation~\eqref{eq:rigidBC} cleared of denominators and its solutions. The punctures are numbered as in the signature, $w\le w'$, and (e) marks a datum of case (e). In the rows with $w$ odd, $w$ divides $n$, as the puncture of order $w$ is $[w^{n/w}]$.
{\small
\begin{longtable}{@{}l@{\quad}l@{\quad}p{0.41\textwidth}@{}}
\toprule
signature, $d=4$ & equation & solutions\\
\midrule
\endfirsthead
\toprule
signature, $d=4$ & equation & solutions\\
\midrule
\endhead
$(2,2,2,2)$ & $\rho_1+\rho_2+\rho_3+\rho_4=0$ & none: $[3,2^{(n-3)/2}]$ and $[2^{(n-1)/2},1]$ are not both type $B$ partitions\\
$(2,2,2,w)$, $w$ odd & $n(w-2)=-w(\rho_1+\rho_2+\rho_3)$ & $(w,n)=(3,9)$: $[2^4,1]^3,[3^3]$ (e);\newline $(w,n)=(5,5)$: $[2^2,1]^3,[5]$ (e)\\
$(2,2,2,w)$, $w\ge4$ even & $n(w-2)=-w(\rho_1+\rho_2+\rho_3)-2\rho_4$ & none: $n\le\frac{3w+2}{w-2}<3w-1$\\
any other & $\frac n3\le-n\chi=-\sum_p\frac{\rho_p}{w_p}\le\frac32$ & none: $-\chi\ge\frac13$, with equality at $(2,2,3,3)$, and $|\rho_p|\le1$, with at most two orders $2$, so $n\le\frac92$, while an even order forces $n\ge3w-1\ge5$\\
\bottomrule
\end{longtable}
\begin{longtable}{@{}l@{\ \ }l@{\ \ }p{0.45\textwidth}@{}}
\toprule
signature, $d=3$ & equation & solutions\\
\midrule
\endfirsthead
\toprule
signature, $d=3$ & equation & solutions\\
\midrule
\endhead
\multicolumn{3}{@{}l}{\emph{$\chi=0$}}\\
$(3,3,3)$ & $\chi=0$ & case (a)\\
$(2,4,4)$ & $2\rho_1+\rho_2+\rho_3=0$ & $\rho_2=\rho_3=-\rho_1$: case (c)\\
$(2,3,6)$ & $3\rho_1+\rho_3=0$ & none\\
\midrule
\multicolumn{3}{@{}l}{\emph{$\chi>0$}}\\
$(2,2,w)$ & $2n=w(\rho_1+\rho_2)+2\rho_3$ & $\rho_1=\rho_2=1$ and $l_3=1$, so $\lambda^3=[n]$: case (b)\\
$(2,3,3)$ & $n=3\rho_1$ & none: $n\le3$, while the order $2$ forces $n\ge5$\\
$(2,3,4)$ & $n=6\rho_1+3\rho_3$ & none: $n\le9$, while the order $4$ forces $n\ge11$\\
$(2,3,5)$ & $n=15\rho_1$ & $n=15$: $[3,2^6],[3^5],[5^3]$ (e)\\
\midrule
\multicolumn{3}{@{}l}{\emph{$\chi<0$}}\\
$(2,3,w)$, $w\ge7$ odd & $n(w-6) =-3w\rho_1$ & $(w,n)=(7,21)$: $[2^{10},1],[3^7],[7^3]$ (e);\newline $(w,n)=(9,9)$: $[2^4,1],[3^3],[9]$ (e)\\
$(2,3,w)$, $w\ge8$ even & $n(w-6)=-3w\rho_1-6\rho_3$ & none: $n\le\frac{3w+6}{w-6}<3w-1$\\
$(2,4,w)$, $w\ge5$ & $n(w-4)=-2w\rho_1-w\rho_2-4\rho_3$ & none: the order $4$ forces $n\ge11$, and $n\le3+\frac{16}{w-4}$, so $w\le6$. This leaves $(w,n)=(5,15)$ and $(6,11)$, with $\rho_1=-1$, where $[2^{(n-1)/2},1]$ is not a type $B$ partition\\
$(2,w,w')$, $w\ge5$ & \begin{tabular}[t]{@{}l@{}}$n(ww'-2w-2w')$\\ $\quad=-ww'\rho_1-2w'\rho_2-2w\rho_3$\end{tabular} & $n\le9$, as $n\bigl(1-\frac2w-\frac2{w'}\bigr)\le1+\frac2w+\frac2{w'}$. So $w$ and $w'$ are odd, as an even order would force $n\ge17$, and they divide $n<2w$. Hence $n=w=w'$ and $w-4=1$:\newline $(w,w',n)=(5,5,5)$, $[2^2,1],[5]^2$ of case (c)\\
other, no order $2$ & $n\bigl(1-\sum_p\frac1{w_p}\bigr)=-\sum_p\frac{\rho_p}{w_p}$ & none: with $t\ge1$ even orders, $-\sum_p\frac{\rho_p}{w_p}\le\frac t4$ and $1-\sum_p\frac1{w_p}\ge1-\frac t4-\frac{3-t}3=\frac t{12}$, as the odd orders are at least $3$ and the even ones at least $4$. So $n\le3$, while an even order forces $n\ge5$\\
\bottomrule
\end{longtable}
}
The data marked (e) are the six data of case (e).

\subsection{Type \texorpdfstring{$D$}{D} off the wall}\label{sec:rzoffwall}
Here $d_n>0$. Put $f_p=n-l_p+\Delta_p$. The identity $\sum_p(n-l_p)=2n+d_n$ and the rank identity give
\[
\sum_pf_p=2n-(n-2)d_n .
\]
Here $f_p=0$ for $[2^{n/2}]$, and $f_p\ge4$ otherwise:
\begin{itemize}[nosep]
\item an even rectangle $[c^{n/c}]$, $c\ge4$, has $f_p=n-2n/c$, where $n\ge2c$;
\item an odd rectangle $[c^{n/c}]$ has $f_p=n-n/c$, where $n\ge2c$;
\item a parabolic puncture has $n-l_p\ge2$ and $\Delta_p\ge2$, as both are positive and even.
\end{itemize}
So $d_n\le2+4/(n-2)$, and as $d_n$ is even, $d_n=2$, or $d_n=4$ and $n=4$. Let $m$ be the number of punctures $[2^{n/2}]$.

\smallskip\noindent\emph{The case $d_n=4$.} Every $f_p=0$, and $d_n=4$ gives $[2^2]^6$.

\smallskip\noindent\emph{The case $d_n=2$.} Then $\sum_pf_p=4$, so exactly one $f_q$ is not zero, and $f_q=4$.
\begin{itemize}[nosep]
\item $\lambda^q$ an even rectangle: $n=4+8/(c-2)\ge2c$, so $c=4$, $n=8$, and $d_n=2$ gives $m=3$: the datum $[2^4]^3,[4^2]$.
\item $\lambda^q$ an odd rectangle: $n=4+4/(c-1)\ge2c$, so $n=6$, where $[2^3]$ is not of type $D$, so $d_n=2$ cannot hold. No datum.
\item $\lambda^q$ parabolic: $n-l_q=\Delta_q=2$, $d_n=2$ gives $m=4$, so $4\mid n$, and $n-4=l_q-2\le\Delta_q$ (Proposition~\ref{cor:smallexcess}) gives $n=4$: the datum $[2^2]^4,[3,1]$.
\end{itemize}
These are three data of case (f).

\subsection{Type \texorpdfstring{$D$}{D}, Euclidean signatures}\label{sec:rzeuclid}
Here $d_n=0$.

\smallskip\noindent\emph{No parabolic puncture.} If $k=0$, then $\sum_p\Delta_p=0$ leaves only odd rectangles, so $\chi=0$ by Proposition~\ref{lem:euler} and the signature is $(3,3,3)$: case (a).

\smallskip\noindent\emph{The signatures with $k\ge1$.} Now $\sum_p\Delta_p=0$ needs an even rectangle, so $4\mid n$, and by Proposition~\ref{cor:smallexcess} every parabolic puncture has $\Delta_p\ge l_p$, as $\Delta_p=l_p-2$ needs $n\equiv2\pmod4$. By Proposition~\ref{lem:euler}, where $\rho_p=0$ in type $D$,
\[
n\chi=\sum_{\mathrm{par}}(\Delta_p-l_p)\ge0 .
\]
By Proposition~\ref{prop:orbi} the signature is
\begin{itemize}[nosep]
\item $(2,2,\infty)$ or $(\infty,\infty)$, where $\chi=0$ and every parabolic puncture has $\Delta_p=l_p$: the rest of this subsection;
\item $(\infty)$ or $(w,\infty)$, where $\chi>0$: \S\ref{sec:rzspherical}.
\end{itemize}
Let $m$ be the number of punctures $[2^{n/2}]$, which are omitted from the signature.

\smallskip\noindent\emph{The partitions with $\Delta=l$.} By Proposition~\ref{cor:smallexcess}, with $a$ even and $b$ odd, they are of three kinds:
\begin{itemize}[nosep]
\item[I.] $[a+1,a^{l-2},a-1]$, with $n=al$;
\item[II.] $[b^4,(b-1)^2]$ or $[(b+1)^2,b^4]$, with $l=6$ and $n=6b\mp2\ge8$;
\item[III.] $[(a+2)^2,a^2]$, with $l=4$ and $n=4a+4\ge12$.
\end{itemize}

\smallskip\noindent\emph{The signature $(2,2,\infty)$.} The elliptic punctures are $[4^{n/4}]$, and the wall condition gives $m=0$ and $l_q=n/2$. So $\lambda^q$ is of kind I with $a=2$, case (d). Kinds II and III would need $n=2l_q$, that is, $n=12$ and $n=8$, but $12$ is not of the form $6b\mp2$, and kind III has $n\ge12$.

\smallskip\noindent\emph{The signature $(\infty,\infty)$.} The wall condition is $l_q+l_{q'}=mn/2$. With $4\mid n$ it gives:
\begin{center}\small
\begin{tabular}{@{}l@{\quad}l@{\quad}p{0.6\textwidth}@{}}
\toprule
kinds & condition & solutions\\
\midrule
I, I & $1/a+1/a'=m/2$ & $(a,a',m)=(4,4,1)$ or $(2,2,2)$: case (d)\\
I, II & $n(\frac m2-\frac1a)=6$ & $m=1$: $n=12+\frac{24}{a-2}$, so $n=16$, $a=8$: $[9,7],[3^4,2^2]$;\newline $m=2$: $n=6+\frac6{a-1}$, so $n=8$, $a=4$: $[5,3],[2^2,1^4]$;\newline $m\ge3$: $n\le6$\\
I, III & $n(\frac m2-\frac1a)=4$ & $m=1$: $n=8+\frac{16}{a-2}$, so $n=12$, $a=6$: $[7,5],[4^2,2^2]$;\newline $m\ge2$: $n\le8$\\
II, II & $mn=24$ & $n=8$, $m=3$: $[2^2,1^4]^2$\\
II, III & $mn=20$ & $n=20$, $m=1$: $[4^2,3^4],[6^2,4^2]$\\
III, III & $mn=16$ & none, as $n\equiv4\pmod8$\\
\bottomrule
\end{tabular}
\end{center}
The first row is case (d), and the other rows give five data of case (f).

\subsection{Type \texorpdfstring{$D$}{D}, spherical signatures}\label{sec:rzspherical}
Here $d_n=0$ and $\chi>0$. There is one parabolic puncture $q$. Write $\lambda=\lambda^q$, $l=l_q$ and $\kappa=n\chi$, so that $\Delta_q=l+\kappa$. As in the spherical case of the proof of Proposition~\ref{thm:typeD}, whose notation $m$, $c$, $l_R$, $\tau$ we keep, the wall condition leaves two cases.
\begin{itemize}[nosep]
\item $(\infty)$. Here $m=3$, $l=n/2$ and $\kappa=n=2l$.
\item $(w,\infty)$. The elliptic puncture is $[c^{l_R}]$ with $c\ge3$ and $l_R$ even, $m\in\{1,2\}$, $l=mn/2-l_R$ and $\kappa=(1+\tau)l_R$.
\end{itemize}
We treat $\kappa<l$ and $\kappa\ge l$ separately. In both cases we arrive at a finite list of triples $(n,l,\Delta_q)$, and the partitions $\lambda$ with these values are found in~\S\ref{sec:rzpartitions}.

\smallskip\noindent\emph{The case $\kappa<l$: the possible $(c,l_R)$.} Here $l<\Delta_q<2l$, so by Proposition~\ref{cor:smallexcess} either $\Delta_q\ge2l-2$, or $\lambda$ is in row 7 or 8 of its table. So $l-\kappa\le6$, and if $l-\kappa=6$, then $\lambda$ is in row 7 and $n=bl\mp2$ with $b$ odd. Moreover,
\begin{align*}
m=1:&\quad l=\tfrac12(c-2)\,l_R,\qquad l-\kappa=\tfrac12(c-4-2\tau)\,l_R,\\
m=2:&\quad l=(c-1)\,l_R,\qquad l-\kappa=(c-2-\tau)\,l_R.
\end{align*}
Here $l_R$ is even, and $4\mid l_R$ for $c$ odd, as $4\mid n=cl_R$. So the solutions of $0<l-\kappa\le6$, that is, of $0<(c-4-2\tau)\,l_R\le12$ for $m=1$ and of $0<(c-2-\tau)\,l_R\le6$ for $m=2$, are
\begin{center}\small
\begin{tabular}{@{}l@{\quad}l@{}}
$m=1$: & $c=5$, $l_R\in\{4,8,12\}$;\quad $c=7$, $l_R=4$;\quad $c=8$, $l_R\in\{2,4,6\}$;\quad $c\in\{10,12\}$, $l_R=2$;\\
$m=2$: & $c=3$, $l_R=4$;\quad $c=4$, $l_R\in\{2,4,6\}$;\quad $c=6$, $l_R=2$.
\end{tabular}
\end{center}

\smallskip\noindent\emph{The case $\kappa<l$, $l-\kappa=6$.} Here $(n,l)$ is $(60,18)$, $(28,10)$, $(48,18)$, $(24,10)$, $(24,18)$ or $(12,10)$, and only $28=3\cdot10-2$ and $12=10+2$ are of the form $bl\mp2$: the data $[2^{14}],[7^4],[3^8,2^2]$ and $[2^6]^2,[6^2],[2^2,1^8]$ of case (f).

\smallskip\noindent\emph{The case $\kappa<l$, $l-\kappa<6$.} Here $(n,l,\Delta_q)$ is
\begin{equation}\label{eq:candidates}
\begin{aligned}
m=1:&\quad (20,6,10),\ (40,12,20)\ \ (c=5);\quad (16,6,10),\ (32,12,20)\ \ (c=8);\quad (20,8,12)\ \ (c=10);\\
m=2:&\quad (12,8,12)\ \ (c=3);\quad (8,6,10),\ (16,12,20)\ \ (c=4).
\end{aligned}
\end{equation}

\smallskip\noindent\emph{The case $\kappa\ge l$: the bound $l\le6$.} This is $(\infty)$, or $(w,\infty)$ with $m=1$ and $c\in\{3,4,6\}$. Then $n=\nu l$ and $\Delta_q=\sigma l$, with
\begin{center}\small
\begin{tabular}{@{}l@{\qquad}cccc@{}}
\toprule
 & $(\infty)$ & $c=3$ & $c=4$ & $c=6$\\
\midrule
$(\nu,\sigma)$ & $(2,3)$ & $(6,3)$ & $(4,3)$ & $(3,2)$\\
\bottomrule
\end{tabular}
\end{center}
By Proposition~\ref{lem:nearrect},
\[
\theta=(T-\eta-\sigma)\,l,\qquad T\le2\sigma+2,\qquad \rho=(\nu-a)\,l ,
\]
the second because $\sigma l\ge\Delta^0-l\ge l(T/2-1)$ by~\eqref{eq:nearrect0}.

\smallskip\noindent\emph{Two bounds on $\theta$.} Of the $T$ boxes, $u$ are removed, in the columns $j\le a$, and $v$ are added, so $u+v=T$ and $v-u=\rho$. The terms of $\theta$ with $j\le a$ sum to at most $u(u+1)$, and those with $j>a$ to at most $v(v+1)$. Let $a$ be even. Among the long columns $z_j$ is largest at $j=a$, where the term is $z_a(z_a-1)$. If $z_a=0$, then $u=0$. If $z_a\ge1$, the terms with $j\le a$ sum to at most $\sum_{j\le a}z_j^2+u-2z_a\le u^2-u$, as $u^2-\sum_{j\le a}z_j^2\ge2z_a(u-z_a)\ge2(u-z_a)$. Among the other columns $z_j$ is largest at $j=a+1$, where the term is again $z_j(z_j-1)$, and the same bound holds with $v$. So $\theta\le u(u-1)+v(v-1)$ for $a$ even. Next, if $\theta=0$, every term vanishes: $z_j\le1$, with $z_j=1$ only at a long column of even index or another column of odd index. As $z_j$ is monotone on the columns of each kind, and consecutive columns have opposite signs, only the columns $a$ and $a+1$ can have $z_j=1$, and then $a$ is even. So $\theta>0$ if $T\ge3$, or if $T\ge1$ and $a$ is odd.

\smallskip\noindent\emph{The two cases.}
\begin{itemize}[nosep]
\item $a=\nu$. Then $\rho=0$ and $u=v=T/2$.

For $c=6$, $a=3$ is odd, so $0<\theta=(T-2)l\le\frac12T(T+2)$ with $T\le6$, and $l\le6$.

For $\sigma=3$, $a$ is even and $\theta=(T-4)l\ge0$, so $T\ge4$ and $\theta>0$. Hence $0<(T-4)l\le\frac12T(T-2)$ with $T\le8$, and $l\le6$.
\item $a\ne\nu$. Then $l\le|\rho|\le T\le2\sigma+2$, so $l\le6$, unless $\sigma=3$ and $l=8$.

In that case $|\rho|=T=8$, $a=\nu\pm1$ is odd, $\theta=5l=40$, and the eight boxes are all added or all removed, in columns with $z_j\le4$. So $\theta\le\sum_jz_j(z_j+1)\le5T$, with equality only for two columns with $z_j=4$ and the sign $+$ in $\theta$, but they are consecutive and have opposite signs.
\end{itemize}
Hence $l\le6$, and $(n,l,\Delta_q)$ is $(\nu l,l,3l)$ with $l\in\{2,4,6\}$ for $\sigma=3$, and $(12,4,8)$ for $c=6$, where $l=2l_R$.

\subsection{The partitions with given \texorpdfstring{$(n,l,\Delta)$}{(n, l, Delta)}}\label{sec:rzpartitions}
It remains to solve, in type $D$ partitions $\lambda$ with $l$ parts,
\begin{equation}\label{eq:rigidsystem}
|\lambda|=n,\qquad \Delta(\lambda)=\Delta ,
\end{equation}
for the triples $(n,l,\Delta)$ found in~\S\ref{sec:rzspherical}: $(\nu l,l,3l)$ with $\nu,l\in\{2,4,6\}$, $(12,4,8)$, and those of~\eqref{eq:candidates}. Here $\Delta(\lambda)$ is the sum of the terms~\eqref{eq:localexcess} over the even numbers (Proposition~\ref{prop:excesssum}). Each triple comes with the other punctures of its datum. The solutions, with their non-zero terms in increasing order of the even number, are:
{\small
\begin{longtable}{@{}l@{\quad}l@{\quad}l@{}}
\toprule
other punctures & $(n,l,\Delta)$ & $\lambda^q$ (non-zero terms)\\
\midrule
\endfirsthead
\toprule
other punctures & $(n,l,\Delta)$ & $\lambda^q$ (non-zero terms)\\
\midrule
\endhead
$[2^{n/2}]^3$ & $(4,2,6)$ & none\\*
 & $(8,4,12)$ & $[5,1^3]$ $(6+6)$\\*
 & $(12,6,18)$ & $[3^3,1^3]$ $(18)$\\
$[2^{n/2}],[4^{n/4}]$ & $(8,2,6)$ & $[7,1]$ $(2+2+2)$\\*
 & $(16,4,12)$ & $[7,3^3]$ $(6+6)$,\quad $[5^3,1]$ $(6+6)$,\quad $[6^2,2^2]$ $(2+8+2)$\\*
 & $(24,6,18)$ & $[5^3,3^3]$ $(18)$\\
$[2^{n/2}],[3^{n/3}]$ & $(12,2,6)$ & $[9,3]$ $(2+2+2)$\\*
 & $(24,4,12)$ & $[9,5^3]$ $(6+6)$,\quad $[7^3,3]$ $(6+6)$,\quad $[8^2,4^2]$ $(2+8+2)$\\*
 & $(36,6,18)$ & $[7^3,5^3]$ $(18)$\\
$[2^6],[6^2]$ & $(12,4,8)$ & $[5,3,2^2]$ $(2+6)$,\quad $[4^2,3,1]$ $(6+2)$\\
\midrule
$[2^{10}],[5^4]$ & $(20,6,10)$ & $[5,3^5]$ $(10)$,\quad $[4^4,2^2]$ $(6+4)$\\
$[2^{20}],[5^8]$ & $(40,12,20)$ & none\\
$[2^8],[8^2]$ & $(16,6,10)$ & $[3^5,1]$ $(10)$,\quad $[4^2,2^4]$ $(4+6)$\\
$[2^{16}],[8^4]$ & $(32,12,20)$ & none\\
$[2^{10}],[10^2]$ & $(20,8,12)$ & $[3^4,2^4]$ $(12)$\\
$[2^6]^2,[3^4]$ & $(12,8,12)$ & $[2^4,1^4]$ $(12)$\\
$[2^4]^2,[4^2]$ & $(8,6,10)$ & $[3,1^5]$ $(10)$\\
$[2^8]^2,[4^4]$ & $(16,12,20)$ & none\\
\bottomrule
\end{longtable}
}
The upper part is the case $\kappa\ge l$, the lower part is~\eqref{eq:candidates}. There are no other solutions. Below $a$ is even and $b$ is odd, as in Proposition~\ref{cor:smallexcess}. As $\Delta>0$, $\lambda$ is not a rectangle, so the multiplicity of an even part, which is even, is at most $l-2$, and every even number from the smallest part to the largest has a non-zero term~\eqref{eq:localexcess}. For $l=4$ and $l=6$ these terms are, according to the multiplicity of the even number in $\lambda$, and listed for $\min(l^-_a,l^+_a)=0,1,\dots$ if it is a part and $1,2,\dots$ if not,
\begin{center}\small
\begin{tabular}{@{}l@{\qquad}l@{\qquad}l@{\qquad}l@{}}
\toprule
 & multiplicity $l-2$ & multiplicity $2<l-2$ & not a part\\
\midrule
$l=4$ & $2$, $4$ & & $6$, $8$\\
$l=6$ & $4$, $6$ & $6$, $12$, $14$ & $10$, $16$, $18$\\
\bottomrule
\end{tabular}
\end{center}
\begin{itemize}[nosep]
\item $l=2$. Both parts are odd, and an even number between them has term $2$. So $\Delta=6$ exactly when the parts differ by $6$, that is, $\lambda=[\frac n2+3,\frac n2-3]$, which needs $n\ge8$.
\item $l=4$. The even parts form pairs, with term $4$ for the middle two parts and $2$ otherwise. Let $i$ even numbers lie strictly between the first two parts or the last two, with term $6$, and $j$ strictly between the second and the third, with term $8$. Then $\Delta$ and the solutions are
\begin{center}\small
\begin{tabular}{@{}l@{\quad}l@{\quad}p{0.58\textwidth}@{}}
\toprule
even parts & $\Delta$ & solutions\\
\midrule
none & $6i+8j$ & $\Delta=12$: $(i,j)=(2,0)$, so the second and the third part are equal, and $\lambda$ is $[b+4,b^3]$, $[b^3,b-4]$ or $[b+2,b^2,b-2]$ with $n=4b+4$, $4b-4$ or $4b$. The first is $[5,1^3]$, $[7,3^3]$, $[9,5^3]$ for $n=8,16,24$, the second is $[5^3,1]$, $[7^3,3]$ for $n=16,24$, as $b\ge5$, and the third does not occur, as $4b$ is not divisible by $8$;\newline $\Delta=8$: $(i,j)=(0,1)$, so $\lambda=[b^2,(b-2)^2]$, but $n=12=4b-4$ gives $b=4$\\
first two or last two & $2+6i+8j$ & $\Delta=12$: none, as $6i+8j\ne10$;\newline $\Delta=8$: $(i,j)=(1,0)$, so $\lambda$ is $[a^2,a-1,a-3]$ or $[a+3,a+1,a^2]$, and $n=12=4a\mp4$ gives $[4^2,3,1]$ and $[5,3,2^2]$\\
middle two & $4+6i$ & none, as $6i$ is not $8$ or $4$\\
all four & $4+8j$ & $\Delta=12$: $j=1$, so $\lambda=[(a+4)^2,a^2]$ with $n=4a+8$, that is, $[6^2,2^2]$, $[8^2,4^2]$ for $n=16,24$, and none for $n=8$, where $a=0$;\newline $\Delta=8$: none\\
\bottomrule
\end{tabular}
\end{center}
\item $l=6$. A part of multiplicity $4$ leaves two other parts. So at most one term is $4$, and no term $14$ occurs with it, as a part of multiplicity $2$ then has four parts on one side. A part of multiplicity $4$ with term $6$ lies between two single parts, which are odd, so it is the only even part. A part of multiplicity $2$ with term $6$ is the largest or the smallest part, so there are at most two of them. The sums of terms equal to $10$ are $10$ and $4+6$, and those equal to $18$ are $18$, $6+12$, $4+14$, $4+4+10$, $4+4+4+6$ and $6+6+6$. Of these, $4+14$, $4+4+10$ and $4+4+4+6$ are excluded, as at most one term is $4$ and none is $14$ with it. So is $6+6+6$: at most two of its three even parts have multiplicity $2$, so one has multiplicity $4$ and term $6$, but it is not the only even part. In $4+6$ and in $6+12$ the term $6$ is that of a part of multiplicity $2$, as there is another even part. So the solutions are
\begin{center}\small
\begin{tabular}{@{}l@{\quad}p{0.46\textwidth}@{\quad}p{0.3\textwidth}@{}}
\toprule
terms & $\lambda$ & solutions\\
\midrule
$10$ & the parts are odd, with one even number between them, which has one part on one side:\newline $[b+2,b^5]$ or $[b^5,b-2]$ & $n=6b\pm2$: $[5,3^5]$, $[3^5,1]$, $[3,1^5]$ for $n=20,16,8$\\
$4+6$ & the parts are even, with two values and no even number between them:\newline $[a^4,(a-2)^2]$ or $[a^2,(a-2)^4]$ & $n=6a-4$ or $6a-8$: $[4^4,2^2]$, $[4^2,2^4]$ for $n=20,16$, and none for $n=8$, where $a=2$\\
$18$ & the parts are odd, with one even number between them, which has three parts on each side:\newline $[b^3,(b-2)^3]$ & $n=6b-6$: $[3^3,1^3]$, $[5^3,3^3]$, $[7^3,5^3]$ for $n=12,24,36$\\
$6+12$ & a pair with one part on one side and three on the other, of which the outer two are the other pair, and no other even number from the smallest part to the largest:\newline $[(a+2)^2,a+1,a^2,a-1]$ or\newline $[a+1,a^2,a-1,(a-2)^2]$ & none: $n=6a\pm4$, while $6\mid n$ for $\Delta=18$\\
\bottomrule
\end{tabular}
\end{center}
\item $l=8$ and $l=12$. Here $\Delta=2l-4$, and Proposition~\ref{cor:smallexcess} leaves the two partitions of row 8 of its table, with $l=8$ and $n=8a-4$ or $8b-4$: they are $[2^4,1^4]$ for $n=12$ and $[3^4,2^4]$ for $n=20$.
\end{itemize}
These are $21$ data. With the three data of~\S\ref{sec:rzoffwall}, the five of the signature $(\infty,\infty)$ and the two with $l-\kappa=6$ they are the $31$ data of case (f), listed in Appendix~\ref{sec:rigidtable}. This proves Theorem~\ref{thm:rankzero}.

\subsection{Family (b) carries regular leaves}\label{sec:familyb}
\begin{proposition}\label{ex:familyb}
Let $n\equiv3\pmod4$. On $\PP^1$ with $D=\{0,1,\infty\}$ there is a regularly stable $SO(n)$-pair with the residue datum $[3,2^{(n-3)/2}]^2,[n]$ of Theorem~\ref{thm:rankzero}(b). Its leaf is a regular leaf of dimension~$0$.
\end{proposition}
\begin{proof}
Here $K(D)\cong\O(1)$. Let $E=\bigoplus_{i=1}^n\O(a_i)$ with
\[
(a_1,\dots,a_n)=(\underbrace{-1,0,\dots,-1,0}_{(n+1)/4\text{ pairs}},\underbrace{1,0,\dots,1,0}_{(n-3)/4\text{ pairs}},1),
\]
that is, $a_i=0$ for even $i$, and $a_i=\mp1$ for odd $i$ in the first and the second half. As $a_{n+1-i}=-a_i$, the form can pair $\O(a_i)$ with $\O(a_{n+1-i})=\O(a_i)^\vee$, and we take the sign $(-1)^i$. Let $\phi$ map $\O(a_{i+1})$ to $\O(a_i)\otimes K(D)$ by a section $f_i$ of $\O(a_i-a_{i+1}+1)$, of degree $0$ or $2$: $f_i=1$ in degree $0$, and $f_i=z(z-1)$ in degree $2$, in an affine coordinate $z$. With the signs $(-1)^i$, $\phi$ is skew exactly when $f_i=f_{n-i}$. This holds, as $a_{n+1-i}=-a_i$ gives $f_i$ and $f_{n-i}$ the same degree. At a point $p$ of $D$ the residue maps $\O(a_{i+1})_p$ to $\O(a_i)_p$ by $f_i(p)$, so its Jordan blocks are cut where $f_i(p)=0$. At $0$ and $1$ this happens for the $f_i$ of degree $2$, which cut $1,\dots,n$ into blocks of sizes $2,\dots,2,3,2,\dots,2$, and at $\infty$ no $f_i$ vanishes. So the residues are of types $[3,2^{(n-3)/2}]$ at $0$ and $1$ and $[n]$ at $\infty$. At a general point no $f_i$ vanishes, so $\phi$ is regular nilpotent there, and its invariant subbundles are the $\ker\phi^j=\O(a_1)\oplus\dots\oplus\O(a_j)$. The isotropic ones, with $j\le(n-1)/2$, have degree $-\lceil j/2\rceil<0$, so the pair is stable. An automorphism $u$ commutes with $\phi$, which is regular nilpotent at a general point, so $u=c\cdot\mathrm{id}+u_0$ with $c$ a constant and $u_0$ nilpotent. As $u$ preserves the form and $\det u=c^n=1$ with $n$ odd, $c=1$. So $u$ is unipotent, and it is trivial, as the automorphism group of a stable pair is finite. Hence $(E,\phi)$ is regularly stable. Its residue datum has rank $0$, so by Proposition~\ref{prop:nontop} with $L=G$ the leaf through $(E,\phi)$ is a point.
\end{proof}

\appendix

\section{Residue data of rank zero, case (f)}\label{sec:rigidtable}

\noindent The table lists the $31$ data of case (f) of Theorem~\ref{thm:rankzero}. They have $d_n=0$ unless marked.

{\small
\begin{longtable}{@{}r@{\quad}l@{}}
\toprule
$n$ & residue datum\\
\midrule
\endfirsthead
\toprule
$n$ & residue datum\\
\midrule
\endhead
4 & $[2^{2}],\ [2^{2}],\ [2^{2}],\ [2^{2}],\ [3,1]$ \quad($d_n=2$)\\*
 & $[2^{2}],\ [2^{2}],\ [2^{2}],\ [2^{2}],\ [2^{2}],\ [2^{2}]$ \quad($d_n=4$)\\
8 & $[2^{4}],\ [4^{2}],\ [7,1]$\\*
 & $[2^{4}],\ [2^{4}],\ [2^{2},1^{4}],\ [5,3]$\\*
 & $[2^{4}],\ [2^{4}],\ [3,1^{5}],\ [4^{2}]$\\*
 & $[2^{4}],\ [2^{4}],\ [2^{4}],\ [5,1^{3}]$\\*
 & $[2^{4}],\ [2^{4}],\ [2^{4}],\ [2^{2},1^{4}],\ [2^{2},1^{4}]$\\*
 & $[2^{4}],\ [2^{4}],\ [2^{4}],\ [4^{2}]$ \quad($d_n=2$)\\
12 & $[2^{6}],\ [3^{4}],\ [9,3]$\\*
 & $[2^{6}],\ [4^{2},2^{2}],\ [7,5]$\\*
 & $[2^{6}],\ [4^{2},3,1],\ [6^{2}]$\\*
 & $[2^{6}],\ [5,3,2^{2}],\ [6^{2}]$\\*
 & $[2^{6}],\ [2^{6}],\ [2^{2},1^{8}],\ [6^{2}]$\\*
 & $[2^{6}],\ [2^{6}],\ [2^{4},1^{4}],\ [3^{4}]$\\*
 & $[2^{6}],\ [2^{6}],\ [2^{6}],\ [3^{3},1^{3}]$\\
16 & $[2^{8}],\ [3^{4},2^{2}],\ [9,7]$\\*
 & $[2^{8}],\ [3^{5},1],\ [8^{2}]$\\*
 & $[2^{8}],\ [4^{2},2^{4}],\ [8^{2}]$\\*
 & $[2^{8}],\ [4^{4}],\ [5^{3},1]$\\*
 & $[2^{8}],\ [4^{4}],\ [6^{2},2^{2}]$\\*
 & $[2^{8}],\ [4^{4}],\ [7,3^{3}]$\\
20 & $[2^{10}],\ [3^{4},2^{4}],\ [10^{2}]$\\*
 & $[2^{10}],\ [4^{2},3^{4}],\ [6^{2},4^{2}]$\\*
 & $[2^{10}],\ [4^{4},2^{2}],\ [5^{4}]$\\*
 & $[2^{10}],\ [5,3^{5}],\ [5^{4}]$\\
24 & $[2^{12}],\ [3^{8}],\ [7^{3},3]$\\*
 & $[2^{12}],\ [3^{8}],\ [8^{2},4^{2}]$\\*
 & $[2^{12}],\ [3^{8}],\ [9,5^{3}]$\\*
 & $[2^{12}],\ [4^{6}],\ [5^{3},3^{3}]$\\
28 & $[2^{14}],\ [3^{8},2^{2}],\ [7^{4}]$\\
36 & $[2^{18}],\ [3^{12}],\ [7^{3},5^{3}]$\\
\bottomrule
\end{longtable}
}

\bibliographystyle{amsalpha}
\bibliography{bib}

\end{document}